\documentclass[reqno]{amsart}
\usepackage[HTML]{xcolor}
\usepackage{pinlabel}
\usepackage{overpic}
\usepackage{svg}
\usepackage{sseq}
\usepackage{mathtools}
\usepackage{amssymb}
\usepackage{etoolbox}

\usepackage[margin=1.175in]{geometry}
\usepackage{multirow}
\usepackage{longtable}
\usepackage{enumerate}
\usepackage{amsmath}
\usepackage{amsfonts}
\usepackage{amssymb}
\usepackage{float}
\usepackage{amsthm}
\usepackage{comment}
\usepackage{amscd}
\usepackage{amsxtra}
\usepackage{epsfig}
\usepackage{slashed}

\usepackage{listings}
\usepackage{color}

\definecolor{dkgreen}{rgb}{0,0.6,0}
\definecolor{gray}{rgb}{0.5,0.5,0.5}
\definecolor{mauve}{rgb}{0.58,0,0.82}

\usepackage{color}
\usepackage[all]{xy}
\usepackage{verbatim}

\usepackage{eucal}
\usepackage{mathrsfs}

\usepackage{graphicx}
\usepackage{tikz-cd}

\usepackage{url}
\usepackage{verbatim}
\usepackage{xy}
\xyoption{all}

\usepackage{amsthm}
\usepackage{tikz}
\usetikzlibrary{decorations.pathreplacing}

\makeatletter
\def\@tocline#1#2#3#4#5#6#7{\relax
  \ifnum #1>\c@tocdepth % then omit
  \else
    \par \addpenalty\@secpenalty\addvspace{#2}%
    \begingroup \hyphenpenalty\@M
    \@ifempty{#4}{%
      \@tempdima\csname r@tocindent\number#1\endcsname\relax
    }{%
      \@tempdima#4\relax
    }%
    \parindent\z@ \leftskip#3\relax \advance\leftskip\@tempdima\relax
    \rightskip\@pnumwidth plus4em \parfillskip-\@pnumwidth
    #5\leavevmode\hskip-\@tempdima
      \ifcase #1
       \or\or \hskip 1em \or \hskip 2em \else \hskip 3em \fi%
      #6\nobreak\relax
    \hfill\hbox to\@pnumwidth{\@tocpagenum{#7}}\par% <---- \dotfill -> \hfill
    \nobreak
    \endgroup
  \fi}
\makeatother

\usepackage[pagebackref]{hyperref}
\renewcommand*{\backref}[1]{}
\renewcommand*{\backrefalt}[4]{%
    \ifcase #1 (Not cited.)%
    \or        $\uparrow$~#2.%
    \else      $\uparrow$~#2.%
    \fi}
\hypersetup{
    colorlinks = true,
    allcolors = [RGB]{40, 51, 138},
}
\usepackage{aliascnt}
\newcommand{\DeclareSharedStatement}[3][lemma]{%
  \newaliascnt{#2}{#1}%
  \newtheorem{#2}[#2]{#3}%
  \aliascntresetthe{#2}%
  \expandafter\providecommand\csname #2autorefname\endcsname{#3}%
}

\newtheorem{lemma}{Lemma}[section]

\DeclareSharedStatement{corollary}{Corollary}
\DeclareSharedStatement{qthm}{Quasi-Theorem}
\DeclareSharedStatement{theorem}{Theorem}
\newtheorem*{theorem*}{Theorem}

\DeclareSharedStatement{proposition}{Proposition}
\DeclareSharedStatement{conjecture}{Conjecture}

\DeclareSharedStatement[abc]{letterprop}{Proposition}

\theoremstyle{definition}

\DeclareSharedStatement{question}{Question}
\DeclareSharedStatement{assumption}{Assumption}
\DeclareSharedStatement{definition}{Definition}
\DeclareSharedStatement{warning}{Warning}
\DeclareSharedStatement{example}{Example}
\DeclareSharedStatement{fact}{Fact}
\DeclareSharedStatement{summary}{Summary}
\DeclareSharedStatement{convention}{Convention}
\DeclareSharedStatement{expectation}{Expectation}
\DeclareSharedStatement{problem}{Problem}
\DeclareSharedStatement{construction}{Construction}
\DeclareSharedStatement{remark}{Remark}
\DeclareSharedStatement{notation}{Notation}
\DeclareSharedStatement{terminology}{Terminology}
\DeclareSharedStatement{exercise}{Exercise}

\numberwithin{equation}{section} % 在每个小节开始时重新编号方程
\DeclareMathOperator{\id}{id}
\DeclareMathOperator{\rk}{rk}

\DeclareMathOperator{\im}{im}

\DeclareMathOperator{\ind}{ind}

\DeclareMathOperator{\coker}{coker}

\DeclareMathOperator{\U}{U}

\DeclareMathOperator{\PD}{PD}

\DeclareMathOperator{\pr}{pr}

\DeclareMathOperator{\Aut}{Aut}
\DeclareMathOperator{\st}{st}
\DeclareMathOperator{\pt}{pt}
\DeclareMathOperator{\GW}{GW}

\DeclareMathOperator{\ev}{ev}
\DeclareMathOperator{\vdim}{vdim}

\DeclareMathOperator{\FOP}{FOP}

\DeclareMathOperator{\ord}{ord}

\DeclareMathOperator{\univ}{univ}

\DeclareMathOperator{\cpt}{cpt}

\DeclareMathOperator{\codom}{codom}

\renewcommand{\graph}{\mathrm{graph}}

\newcommand{\Rtriv}{\underline{\mathbf{R}}}
\newcommand{\Ctriv}{\underline{\mathbf{C}}}

\newcommand{\Z}{\mathbb{Z}}
\newcommand{\R}{\mathbb{R}}
\newcommand{\C}{\mathbb{C}}

\newcommand{\mono}{\hookrightarrow}

\newcommand{\g}{\gamma}
\renewcommand{\phi}{\varphi}

\newcommand{\bP}{\mathbf{P}}

\newcommand{\D}{\mathcal{D}}
\newcommand{\E}{\mathcal{E}}

\renewcommand{\U}{\mathcal{U}}
\newcommand{\Ubar}{\overline{\mathcal{U}}}

\newcommand{\M}{\mathcal{M}}
\newcommand{\V}{\mathcal{V}}
\newcommand{\Mbar}{\overline{\mathcal{M}}}
\newcommand{\Mbarmu}{\overline{\mathcal{M}}{}^\mu}
\newcommand{\CP}{\mathbb{CP}}

\newcommand{\inv}{^{-1}}
\newcommand{\ve}{\varepsilon}

\newcommand{\qand}{\quad\text{and}\quad}

\newcommand{\lto}{\longrightarrow}
\newcommand{\lmapsto}{\longmapsto}

\newcommand{\frd}{\mathfrak{d}}

\newcommand{\frg}{\mathfrak{g}}
\newcommand{\fro}{\mathfrak{o}}
\newcommand{\frZ}{\mathfrak{Z}}
\newcommand{\frM}{\mathfrak{M}}
\newcommand{\frX}{\mathfrak{X}}

\newcommand{\frT}{\mathfrak{T}}

\newcommand{\Y}{\mathcal{Y}}
\newcommand{\W}{\mathcal{W}}
\newcommand{\F}{\mathcal{F}}

\newcommand{\K}{\mathcal{K}}
\newcommand{\MM}{\overline{M}}
\newcommand{\ov}{\overline}
\newcommand{\eu}{{\sf eu}}
\newcommand{\sM}{\mathscr{M}}
\newcommand{\sC}{\mathscr{C}}
\newcommand{\sP}{\mathscr{P}}
\newcommand{\sS}{\mathscr{S}}

\usepackage[bbgreekl]{mathbbol}

\usepackage{mathrsfs}

\usepackage[alphabetic,backrefs,msc-links]{amsrefs}

\title{FOP invariants, symplectic  rational connectedness and the order of the fundamental group}

\author{Tian-Jun Li and Lauren Pusey-Nazzaro}
\AtEndDocument{{\footnotesize
\textsc{School of Mathematics, University of Minnesota, Minneapolis, MN, US} \par   
        \textit{E-mail address}: \texttt{lixxx248@umn.edu} \par
		\addvspace{\medskipamount}
		\textsc{School of Mathematics, University of Minnesota, Minneapolis, MN, US} \par
		\textit{E-mail address}: \texttt{pusey005@umn.edu} \par
\date{today}  		
}}
\usepackage{microtype}
\begin{document}

\begin{abstract}
Using integrality of the FOP invariants of Bai-Xu, we bound the order of $\pi_1(X)$ of a FOP rationally connected symplectic manifold $(X,\omega)$. Via the equivalence of genus zero GW invariants and FOP invariants on semipositive manifolds, we give explicit bounds for symplectic Fano hypersurfaces in $\CP^N$. In particular, we show that all degree 2 symplectic hypersurfaces are rationally connected and simply connected.
\end{abstract}

\maketitle

\begingroup
\setlength{\parskip}{0pt}
\tableofcontents
\endgroup

%%%%%%%%%%%%%%%%%%%%%%%%%%%%%%%%%%%%%%%%
\section{Introduction}%%%%%%%%%%%%%%%%%%
%%%%%%%%%%%%%%%%%%%%%%%%%%%%%%%%%%%%%%%%

Let $(X,\omega)$ be a closed symplectic manifold of real dimension $2n$.
Bai and Xu \cite{BX} constructed integer-valued Gromov-Witten type invariants for $(X,\omega)$.

To describe the construction, suppose that $(G,V,E,s)$ is a global Kuranishi chart for the moduli space $\Mbar_{0,k}(X,A;J)$ of stable genus $0$ $J$-holomorphic maps representing the class $A \in H_2(X;\Z)$ (see \autoref{def:GKC}).
Here $G$ is a compact Lie group, $V$ is a $G$-manifold, $E \to V$ is a $G$-vector bundle, and $s\colon V \to E$ is a $G$-equivariant section such that $s\inv(0)/G \cong \Mbar_{0,k}(X,A;J)$. Global Kuranishi charts for $\Mbar_{g,k}(X,A;J)$ were introduced in symplectic topology by Abouzaid-McLean-Smith \cites{AMS21,AMS24} and Hirschi-Swaminathan \cite{HirschiSwaminathan2024}. We work with genus 0 invariants in this paper. 

The manifold $V$ is equipped with a $G$-invariant continuous map 
\[
\ev = (\ev_1,\dots,\ev_k)\colon V \lto X^{\times k}
\]
which agrees with the $k$-point evaluation map along $\Mbar_{0,k}(X,A;J)$.
Let $a_1,\dots,a_k$ be integral cohomology classes on $X$, and let 
\[
\vdim = 2(3-n) + 2\langle c_1(TX) , A\rangle + 2k
\]
denote the (real) expected dimension of $\Mbar_{0,k}(X,A;J)$.
Bai and Xu construct an integral homology class 
\[
[\Mbar_{0,k}(X,A;J)]^{\rm FOP}_* \in H_{\vdim}(X^{\times k};\Z),
\]
which is a symplectic deformation invariant of $(X,\omega)$, by \cite{BX}*{Theorem 1.7}. Roughly speaking, this invariant accounts for $J$-holomorphic curves with trivial automorphism group. In fact, \cite{BX} define a family of symplectic deformation invariants indexed by \emph{isotropy type}, which accounts for the deformation and obstruction representation of a $J$-holomorphic curve.

\begin{definition}\label{def:BX_invariant}
    Assume that the cohomology classes $a_1,\dots,a_k \in H^*(X;\Z)/{\rm torsion}$ have total degree $\sum_i \deg(a_i) = \vdim$. We define the \emph{FOP invariants with trivial isotropy type} as the integers
    \begin{equation}\label{eq:FOP_correlator}
        \langle a_1,\dots,a_k\rangle^{X,\FOP}_{0,A,k}:= [\Mbar_{0,k}(X,A;J)]^{\rm FOP}_* \cap (\pr_1^* a_1\cup \cdots \cup \pr_k^*a_k),
    \end{equation}
    where $\pr_j \colon X^{\times k} \to X$ is projection to the $j$th factor.
\end{definition}

\subsection{FOP rational connectedness and \texorpdfstring{$|\pi_1(X)|$}{the order of fundamental groups}}
Let $[\pt] \in H^{2n}(X;\Z)$ denote cohomology class Poincar\'e dual to a point.
\begin{definition}
    A closed symplectic manifold $(X,\omega)$ is called \emph{FOP rationally connected} if there exists a non-zero FOP invariant of the form
    \begin{equation}\label{eq:FOP_rat_conn}
    \langle [\pt],[\pt],a_1,\dots,a_k \rangle_{A,0,k+2}^{X,\FOP} 
    \end{equation}
    for some cohomology classes $a_1,\dots,a_k \in H^*(X;\Z)/{\rm torsion}$ and spherical class $A \in H_2(X;\Z)$. 

    We call $(X,\omega)$ \emph{symplectically rationally connected} if there exists some non-zero GW invariant of the form 
    \[
    \langle [\pt],[\pt],a_1,\dots,a_k \rangle_{A,0,k+2}^X.
    \]
\end{definition}

The motivation for these definitions stems from birational geometry.
A smooth complex projective variety is called \emph{rationally connected} if there is a (possibly nodal) rational curve through any two generic points in the variety. 
Campana \cite{Campana1991} proved that rationally connected varieties are simply connected. 
More recently, Pieloch \cite{Pieloch} proved that symplectically rationally connected manifolds $(X,\omega)$ have finite fundamental group.

One advantage of FOP invariants over GW invariants is their integrality. This feature is exploited by Bai-Xu \cite{BaiXu2022Arnold,BaiXu2026} in their proof of the Arnold conjecture over the integers, and by Bai-Pomerleano-Xu \cite{BPX24} in their study of cohomology of Hamiltonian fibrations over rationally connected bases, with coefficients in any field, to name a few examples.

Using the integer-valued FOP invariants, we prove the following divisibility result:

\begin{theorem}\label{thm:pi1_divisibility}
    Suppose that $(X,\omega)$ is a closed symplectic manifold admitting a non-zero FOP invariant with $k \ge 2$ point insertions:
    \[
    \left\langle [\pt],\dots,[\pt],a_1,\dots,a_r \right\rangle_{A,0,k+r}^{X, \FOP} = N \ne 0.
    \]  
    Then $\pi_1X$ is finite and $N$ is divisible by $|\pi_1 X|^{k-1}$. In particular, when $N=\pm1$, $X$ is simply connected.
\end{theorem}

\begin{remark}
    In this paper, we mainly focus on computing 2-point FOP invariants, but we point out that non-zero FOP invariants with $k >2$ point insertions give sharper bounds on the order of $\pi_1(X)$.
\end{remark}

\begin{remark}[cf. \autoref{rmk:isotropy_types}]
    We have stated \autoref{thm:pi1_divisibility} using the FOP invariant with trivial isotropy type. The proof only requires an isotropy type $\theta$ and a genus 0 FOP invariant $[\Mbar_{0,k}(X,A;J)]^{\FOP}_\theta$ whose projection to $H_{\vdim}(X^{\times k};\Z)$ is a non-zero multiple of the fundamental class $[X^{\times k}]$. 
\end{remark}

\begin{remark}
    Note that \autoref{thm:pi1_divisibility} applies to arbitrary symplectic manifolds. However, FOP invariants are rather new, and tools for their computation are lacking. 
\end{remark}

\begin{remark}
    Recently, Zhou \cite{Zhou2026} established a homotopy rigidity result for closed symplectic manifolds $(X,\omega)$ with integral symplectic form $\omega$, admitting a 2-point GW invariant $\langle \pt,\pt_{0,A,2}^X \ne 0$ such that $\omega(A) = 1$. (In particular, $A \in H_2(X;\Z)$ is a primitive class.) Then \cite[Theorem A]{Zhou2026} proves that $X$ is simply connected and rationally homotopic to $\CP^N$. 
\end{remark}

In special situations, we can explicitly compute a 2-point FOP invariant of certain symplectic manifolds. Our first result in this direction is:
\begin{corollary}\label{cor:McDuff_LiRuan_SRC}
If $(X,\omega)$ contains a symplectic divisor $i\colon D \hookrightarrow X$ which is symplectomorphic to $\mathbb {CP}^{n-1}$ and has normal Chern number 1 or 2, then $(X, \omega)$ admits an FOP invariant 
     \[
    \left\langle [\pt],[\pt] \right\rangle_{0,2,A}^{X, \FOP} = 1.
    \]
Therefore $(X, \omega)$ is FOP rationally connected, and $X$ is simply connected. 
\end{corollary}

In the Chern number $m=1$ case, the Eliashberg-Floer-McDuff theorem \cite{McDuff1991Contact} proves that $X\setminus D$ is diffeomorphic to a ball provided $\omega$ vanishes on $\pi_2(X\setminus D)$. On the other hand, \autoref{cor:McDuff_LiRuan_SRC} makes no assumption on $X \setminus D$, and concludes $\pi_1(X) = \{0\}$. In the $m\ge 2$ case, Hu-Ruan \cite[Theorem 1.2]{HuRuan2013} prove that $X$ is symplectically rationally connected. We expect that \autoref{cor:McDuff_LiRuan_SRC} continues to hold for Chern number $m \ge 3$. 

In this paper, we apply \autoref{thm:pi1_divisibility} to symplectic Fano hypersurfaces in $\CP^N$, where we can calculate FOP invariants via the equivalence with genus 0 GW invariants. 
More generally, when $(X,\omega)$ is semipositive and $g=0$, GW invariants are integers constructed using pseudocycles by Ruan-Tian \cite{RT95} and McDuff-Salamon \cite{McDuff_Salamon}. 
In this setting, \S\ref{sec:FOP_appendix} proves: 

\begin{theorem}\label{thm:FOP_GW_correlator_equality}
When $(X,\omega)$ is semipositive, genus 0 FOP invariants and GW invariants coincide:
\[
\langle a_1,\dots,a_k\rangle^{X,\FOP}_{0,A,k} = \langle a_1,\dots,a_k\rangle^{X}_{0,A,k}.
\]
\end{theorem}
More precisely, \autoref{thm:FOP_GW_equality} proves that the Ruan-Tian pseudocycle determines the same homology class in $X^{\times k}$ as $[\Mbar_{0,k}(X,A;J)]^{\FOP}_*$. Pairing the homology class with insertions $a_1,\dots,a_k$ produces the numerical equality in \autoref{thm:FOP_GW_correlator_equality}.

\subsection{Symplectic Fano hypersurfaces in \texorpdfstring{$\CP^N$}{projective space}}
A basic result in birational algebraic geometry is that Fano varieties are rationally connected \cite{Campana1992,KollarMiyaokaMori1992Fano}. 
Degree $d\leq N$ algebraic hypersurfaces in $\CP^N$ are Fano varieties, hence rationally connected and simply connected by \cite{Campana1991}. 
Moreover, algebraic Fano hypersurfaces of a given degree are all symplectomorphic. 

On the other hand, much less is known about symplectic Fano hypersurfaces in $\CP^N$. 
We call $(X, \omega)$ \emph{symplectic Fano} if $\omega$ is deformation equivalent to a positive monotone form. Symplectic hypersurfaces of degree $d$ in $\CP^N$ are Fano if $d\leq N$. 

Hind \cite{Hind} studies degree 1 and 2 symplectic hypersurfaces in $\CP^3$; by \cite[Theorem 1.1]{Hind}, these hypersurfaces are symplectomorphic to $\CP^2$ and $\CP^1 \times \CP^1$, respectively. 
In the lowest degree $d=1$, forthcoming work of Cieliebak-Zhou \cite{CieliebakZhou2026} establishes some rigidity results for symplectic hypersurfaces in $\CP^N$. 

By counting degree 2 curves with local tangency constraints, as developed by Cieliebak-Mohnke \cite{CM_hypersurface,CM_lagrangian} and McDuff-Siegel \cite{McDuff_Siegel}, we show:

\begin{theorem}\label{prop:3pt_conic_count}
    Let $X\subset \CP^N$ be a degree $d>0$ symplectic Fano hypersurface. Assume that $k := N + 2 - 2d \ge 0$. Then
    \[
    \sum_{i_*\beta = 2L} \langle \pt,\pt,h^{k+1} \rangle_{0,3,\beta}^X = d!(d-1)!.
    \]
    Consequently, a degree $d$ symplectic hypersurface with  $2d\leq N+2$ is symplectically rationally connected.
\end{theorem}
Beyond \autoref{prop:3pt_conic_count}, we speculate that all symplectic Fano hypersurfaces in $\CP^N$ are symplectically rationally connected. 

We now use \autoref{prop:3pt_conic_count} to bound the order of $\pi_1(X)$, using \autoref{thm:pi1_divisibility}.

\begin{theorem}
    Suppose that $X \subset \CP^N$ is a degree $d$ symplectic hypersurface, where $2d \le N+2$. Then the order of $\pi_1(X)$ is a factor of  $d!(d-1)!$. Moreover, symplectic quadric hypersurfaces in $\CP^N$ are simply connected.
    \begin{proof}
        For general degree $d$ hypersurfaces $X \subset \CP^N$, the bound $|\pi_1(X)| \le d!(d-1)!$ follows from the computation \autoref{prop:3pt_conic_count}, the equality of FOP and GW invariants (\autoref{thm:FOP_GW_correlator_equality}), and the main divisibility result (\autoref{thm:pi1_divisibility})
        When $d=2$, the insertion $h^{k+1} =h^{N-1} = 2 \pt$, where $\pt$ is the point class on the quadric $X$. Hence, the 2-point invariant
        \[
        \sum_{i_*\beta = 2L} \langle \pt,\pt,h^{k+1} \rangle_{0,3,\beta}^X  = 2 \sum_{i_*\beta = 2L} \langle \pt,\pt, \pt \rangle_{0,3,\beta}^X = d!(d-1)! = 2.
        \]
        Then $X$ admits a GW invariant with 3 point insertions whose value is 1. Hence $X$ is simply connected. 
    \end{proof}
\end{theorem}

\begin{remark}
    In the case $k=0$, we can also apply the divisor axiom to the invariants in \autoref{prop:3pt_conic_count}:
    \[
    \langle \pt,\pt,h^{k+1} \rangle_{0,3,\beta}^X = \langle \pt,\pt,h^{1} \rangle_{0,3,\beta}^X = (2L \cdot X) \langle \pt,\pt \rangle_{0,3,\beta}^X,
    \]
    which improves the bound on $\pi_1(X)$ by a factor of 2. 
\end{remark}

\subsection*{Organization} In \S\ref{sec:pi1_finiteness_FOP}, we prove the divisibility result of \autoref{thm:pi1_divisibility} based on FOP invariants. In \S\ref{sec:Fano_hypersurfaces}, we focus on computing the 2-point GW invariant of symplectic Fano hypersurfaces $X \subset \CP^N$ referred to in \autoref{prop:3pt_conic_count}. Towards this end, we recall the definition of McDuff-Siegel invariants, enumerating curves in with local tangency constraints in $\CP^N$. We prove a comparison between tangency invariants in $\CP^N$ and 2-point invariants of the hypersurface $X$, culminating in \autoref{cor:tangency_equals_GW_of_X}. The tangency invariant in $\CP^N$ is explicitly computed in \autoref{prop:Bezout_count}, independent of the symplectic hypersurface $X$. Finally, \S\ref{sec:FOP_appendix} proves the equivalence between genus 0 GW invariants and FOP invariants of semipositive symplectic manifolds. 

\subsection*{Acknowledgements}
The second author thanks Shaoyun Bai and Guangbo Xu for valuable feedback and correspondences regarding the material in \S\ref{sec:FOP_appendix}. In particular, Shaoyun Bai pointed out a major error in an early draft of the material in \S\ref{sec:FOP_appendix}.

\subsection*{Declaration of AI use} This manuscript is entirely human written. The authors queried an LLM regarding a generalization of Cieliebak-Mohnke's calculation \cite[Proposition 3.4]{CM_lagrangian} of 1-point tangency invariants in $\CP^N$ to 2-point tangency invariants. The LLM suggested the algebraic description of the universal conic $\sC$ in \autoref{prop:Bezout_count}. The mathematical ideas and proofs in the rest of the paper were developed without AI assistance.

%%%%%%%%%%%%%%%%%%%%%%%%%%%%%%%%%%%%%%%%%%%%%%%%%%%%%%%%%%%%%%%%%%%%%%%%%%%%%%%%%%%%%%%%%%
\section{The order of fundamental groups and FOP invariants}\label{sec:pi1_finiteness_FOP}
%%%%%%%%%%%%%%%%%%%%%%%%%%%%%%%%%%%%%%%%%%%%%%%%%%%%%%%%%%%%%%%%%%%%%%%%%%%%%%%%%%%%%%%%%%
\subsection{Basic definitions}
Let $(X,\omega)$ be a closed symplectic manifold of real dimension $2n$.

\begin{definition}\label{def:GKC}
    A \emph{global Kuranishi chart} is a quadruple $(G,V,E,s)$ where
    \begin{enumerate}[(a)]
        \item $G$ is a compact Lie group,
        \item $V$ is a smooth manifold equipped with a smooth $G$-action with finite stabilizers\footnote{Such a $G$-action is called \emph{almost free}.},
        \item $E \to V$ is a smooth $G$-equivariant vector bundle, and
        \item $s\colon V \to E$ is a smooth $G$-equivariant section.
    \end{enumerate}
    If $Z$ is a topological space, a \emph{global Kuranishi chart for $Z$} consists of a global Kuranishi chart $\K= (G,V,E,s)$ and a homeomorphism $Z \to s\inv(0)/G$; the \emph{virtual dimension} of $\K$ is  $\dim V - \dim E - \dim G$. 
\end{definition}

Global Kuranishi charts for $\Mbar_{g,k}(X,A,J)$ were first constructed by Abouzaid-McLean-Smith \cite{AMS21} (genus zero), and  independently extended to all genus by Abouzaid-McLean-Smith \cite{AMS24} and Hirschi-Swaminathan \cite{HirschiSwaminathan2024}. 

\begin{proposition}[{Abouzaid-McLean-Smith \cite{AMS21}, Hirschi-Swaminathan \cite{HirschiSwaminathan2024}}]\label{prop:global_chart_existence}
    There exists a smooth, {stably complex} global Kuranishi chart $(G,V,E,s)$ for $\Mbar_{g,k}(X,A;J)$, whose virtual dimension is the expected dimension of $\Mbar_{g,k}(X,A;J)$. Furthermore, there exists a continuous $G$-invariant map $V \lto X^{\times k} \times \Mbar_{g,k}$ extending the evaluation-stabilization map $\ev \times \st$. 
\end{proposition}

The FOP invariants, introduced by Bai-Xu \cite{BX} are defined using a global Kuranishi chart for $\Mbar_{g,k}(X,A;J)$, equipped with a stable complex structure. For a more thorough review of the construction, see \S\ref{sec:FOP_appendix}.

\begin{remark}\label{rmk:isotropy_types}
    The paper \cite{BX} defines a family of symplectic invariants indexed by ``isotropy types'' of the moduli space $\Mbar_{g,k}(X,A;J)$. See \cite{BX}*{\S3.2} for the definition. Roughly speaking, an isotropy type of a stable map $u$ in $\Mbar_{g,k}(X,A;J)$ is the virtual representation of $\Aut(u)$ acting on the finite-dimensional deformation and obstruction spaces of $u$. Different isotropy types $\theta$ lead to symplectic invariants
    \[
    [\Mbar_{g,k}(X,A;J)]^{\FOP}_\theta \in H_*(X^{\times k} \times \overline{M}_{g,k};\Z)
    \]
    with potentially different homological degrees. Here, $\overline{M}_{g,k}$ denotes the coarse space of $\Mbar_{g,k}$, the Deligne-Mumford moduli space of $k$-pointed genus $g$ stable curves.
\end{remark}

\subsection{Lifting the evaluation map}\label{subsec:lifting_ev}
We return to the setting of \autoref{thm:pi1_divisibility}.
In this subsection, we construct a lift $\widetilde \ev \colon V \to \mathscr D_X$ of the evaluation map $\ev \colon V \to X^{\times k}$, where $\mathscr D_X$ is a covering of $X^{\times k}$ constructed from the diagonal action of $\pi_1X$ on the universal cover of $X^{\times k}$.

Let $\tilde X $ denote the universal cover of $X$. 
The group $\Gamma = \pi_1 X$ on $\tilde X^{\times k}$ by deck transformations. For $g \in \Gamma$ and $(\tilde x_0,\dots,\tilde x_k) \in \tilde X^{\times k}$, the action is given by
\[
g \cdot (\tilde x_0,\dots,\tilde x_k) = (g\tilde x_0,\dots,g\tilde x_k).
\] 
\begin{definition}
    We define the orbit space of the $\Gamma$ action to be 
    \[
    \mathscr D_X  := \tilde X^{\times k}/ \Gamma.
    \]
    The manifold $\mathscr D_X$ is endowed with a smooth structure and orientation such that the quotient map
    \[
    q \colon \mathscr D_X \lto X^{\times k}
    \] 
    is a smooth, orientation-preserving covering map with $|\Gamma|$ sheets. 
\end{definition}
To construct the lift, one standard lemma is required.

\begin{lemma}\label{lem:lift_germ}
    Let $p\colon \tilde Y \to Y$ be a covering map.
	Let $T$ be a metrizable space and suppose that $T_0 \subset T$ compact. Let $f \colon T \to Y$ be a map and let $\tilde f \colon T_0 \to \tilde Y$ be a lift of $f|_{T_0}$. Then $\tilde f$ extends to a neighborhood of $T_0$ in $T$, and any two extensions agree on some neighborhood of $T_0$.
\end{lemma}
% \todo{Proof needed?}

\subsubsection{Global Kuranishi chart}
Let $(G,V,E,s)$ denote a global Kuranishi chart for the Gromov-Witten moduli space $\Mbar_{0,k+r}(X,A;J)$. Namely, $G$ is a compact Lie group, $s\colon V \to E$ is a $G$-equivariant section of a $G$-vector bundle $E$ over a smooth $G$-manifold $V$, and  there is an isomorphism of orbispaces
\[
s\inv(0)/G \cong \Mbar_{0,k+r}(A;J).
\] 
We briefly describe the manifold $V$, whose construction is due to Abouzaid-McLean-Smith \cites{AMS21,AMS24} (see also \cite{HS24}). 
An explicit description of the obstruction bundle and section are not required for our purposes here; see \cite[\S6.2]{AMS21} or \cite[\S3.1]{BPX24} for these definitions.

\subsubsection{Thickening}
The manifold $V$ is called the \emph{thickening} of the moduli space $\Mbar_{0,k+r}(A;J)$.
An element of $V$ is a tuple
\[ 
v = (\rho, u, e, F),
\]
where
\begin{itemize}
    \item $\rho$ is a genus 0 degree $d$ stable map to $\CP^d$ which is not contained in any hyperplane $\CP^{d-1}\subset \CP^d$ (cf. \cite[Definition 6.3]{AMS21}).  Here, $d = \Omega(A)>0$ is determined by an auxiliary integral symplectic form $\Omega$ on $X$. The space of such maps will be denoted $\mathcal F \subset \Mbar_{0,k+r}(\CP^d,d)$. The universal curve over $\mathcal F$ will be denoted
    \[
    \pi_{\mathcal C}\colon \mathcal C \lto \mathcal F.
    \]
    Both $\mathcal C$ and $\mathcal F$ are smooth quasi-projective varieties \cite[Lem. 6.4]{AMS21}.
    If $\rho \in \mathcal F$, there is a closed holomorphic embedding $C_\rho \to \mathcal C$ onto the fiber of $\mathcal C$ over $\rho$. We will often identify $C_\rho$ with its image in $\mathcal C$.

    \item $u$ is a smooth map $C_\rho \to X$ where $C_\rho$ is the fiber of the universal curve over $\rho \in \mathcal F$.

    \item $e$ belongs to a finite-dimensional $G$-vector space (the so-called finite-dimensional approximation scheme \cite[Definition 4.1]{AMS24}), where $G = U(d+1)$ is the unitary group.

    \item $F$ is a basis for the space of global holomorphic sections of $L_u$, the unique hermitian holomorphic line bundle on $C_\rho$ having curvature $-2\pi i u^* \Omega$ (cf. \cite[Lemma 6.8]{AMS21}).
\end{itemize}
The map $u$ satisfies a ``thickened'' version of the Cauchy-Riemann equation with inhomogeneous term determined by $e$. For further details see \cite[\S6]{AMS21}.

To define the topology on $V$, we identify the map component
\[
u\colon C_\rho \lto X
\]
of $v =(\rho,u,e,F)$ with its graph:
\[
{\rm graph}(u) \subset \mathcal{C} \times X,
\]
which is a closed subset of $\mathcal C \times X$ homeomorphic to $C_\rho$. Then $V$ is equipped with the Hausdorff topology on closed subsets of $\mathcal C \times X$. By \cite[Lem. 6.14]{AMS21}, this topology on $s\inv(0)$ gives rise to the usual Gromov topology on $\Mbar_{0,k+r}(A;J)$ after passing to the $G$-quotient.

\subsubsection{Lifting the evaluation map}

\begin{proposition}\label{prop:evtilde_extension}
    There exists an open neighborhood $W$ of $s\inv(0)\subset V$ and a $G$-invariant lift $\tilde \ev\colon W \to \mathscr D_X$ of the evaluation map $\ev\colon W\to X^{\times k}$. 
    \begin{proof}
        For $v = (\rho, u,e,F)$ in $V_0$, the domain of the map $u\colon C_\rho\to X$ is simply connected and hence $u$ admits a lift
        \[
        \tilde u\colon C_\rho \lto \tilde X
        \]
        by \cite[Prop. 1.33]{Hatcher}.
        Let $z_1,\dots,z_k \in C_{\rho}$ denote the first $k$ marked points. Define
        \[
        \widetilde \ev\colon V_0 \lto \mathscr D_X \quad \text{by} \quad \widetilde \ev(\rho,u,e,F) := [\tilde u(z_1),\dots,\tilde u(z_k)].
        \]
        First, $\widetilde \ev$ is well-defined: any two choices of lift $\tilde u, \tilde u'$ differ by a deck transformation $g \in \Gamma$. Thus 
        \[
        (\tilde u(z_1),\dots, \tilde u(z_k)) = g \cdot (\tilde u'(z_1),\dots, \tilde u'(z_k)) \quad \text{in} \quad \tilde X^{\times k}.
        \]
        Therefore $[\tilde u(z_1),\dots,\tilde u(z_k)] = [\tilde u'(z_1),\dots,\tilde u'(z_k)]$ in $\mathscr D_X$. 

        The lift $\tilde u$ defines a map of the graph
        \[
        \ell_u\colon \graph(u) \to \tilde X \quad \text{given by} \quad (z,u(z)) \mapsto \tilde u(z).
        \]
        Furthermore, 
        \[
        p\circ \ell_u = \pr_X|_{\graph(u)}
        \]
        where $\pr_X \colon \mathscr C \times X \to X$ denotes the projection.

        Applying \autoref{lem:lift_germ}, we obtain an open neighborhood $U$ of $\graph(u)$ in $\mathscr C \times X$ and a continuous lift $\ell$ which extends $\ell_u$: 
        \[
        \ell \colon U \to \tilde X \quad \text{such that} \quad p \circ \ell = \pr_X|_U.
        \]
        Since $\ell$ extends $\ell_u$, we have
        \begin{equation}\label{eq:tilde_ev_as_lift}
            \tilde \ev(\rho,u,e,F) = [\ell(z_1),\dots,\ell(z_k)].
        \end{equation}
        With the preceding understood, we claim that the map $\widetilde \ev$ is continuous. 
        
        Now suppose that a sequence $v_\nu = (\rho_\nu, u_\nu, e_\nu, F_\nu)$ converges to $v \in V$. Then the first $k$ marked points $(z_{1,\nu},\dots,z_{k,\nu})$ in the domains converge to $(z_1,,\dots,z_k)$, and the graphs
        \begin{equation}\label{eq:graph_conv}
            \graph(u_\nu) \lto \graph(u)
        \end{equation}
        in the Hausdorff topology. Fix auxiliary metrics on $\mathcal C$ and $X$. We claim that for $i=1,\dots,k$, 
        \[
        u_\nu(z_{i,\nu}) \lto u(z_{i}).
        \]
        Indeed, by Hausdorff convergence \eqref{eq:graph_conv}, there exists points $(w_{i,\nu}, u(w_{i,\nu})) \in \graph(u_\nu)$ such that 
        \begin{equation}\label{eq:1/j_ineq}
            d_{\mathscr C}(z_{i,\nu}, w_{i,\nu}) + d_X(u_\nu(z_{i,\nu}),u(w_{i,\nu})) \le d_H(\graph(u_\nu),\graph(u)) + 1/\nu,
        \end{equation}
        where $d_H$ denotes the Hausdorff metric. As $\nu \to \infty$, the left-hand side tends to zero, and hence $w_{i,\nu} $ converges to the marked point $z_i$. Continuity of $u$ implies that 
        \[
        u(w_{i,\nu}) \lto u(z_i).
        \]
        Hence, \eqref{eq:1/j_ineq} implies that as $\nu \to \infty$, 
        \[
        d_X(u_\nu(z_{i,\nu}),u(z_i)) \le d_X(u(w_{i,\nu}), u(z_i)) + d_X(u_j(z_{i,\nu}),u(w_{i,\nu})) \lto 0.
        \]
        So for $i=1,\dots,k$, the graphs of the marked points $z_i$ satisfy
        \[
        (z_{i,\nu}, u_{\nu}(z_{i,\nu})) \lto (z_i, u(z_)) \in \graph (u).
        \]
        By continuity of the lift $\ell$ and \eqref{eq:tilde_ev_as_lift}, we obtain 
        \[
        \tilde \ev(\rho_\nu,u_\nu,e_\nu,F_\nu) \lto \ev(\rho,u,e,F).
        \]
        Therefore $\tilde \ev$ is continuous. Moreover,  $\tilde \ev$ descends to the quotient $s\inv(0)/G \cong \Mbar_{0,k+2}(A;J)$ because stable map automorphisms preserve marked points on the domain. 
        
        Now, because $s\inv(0)/G \cong \Mbar_{0,k+r}(X,A;J)$ is compact, \autoref{lem:lift_germ} provides an extension of $\widetilde \ev$ to a neighborhood $W\supset \Mbar_{0,k+r}(X,A;J)$ inside $V$.
        This completes the proof.
    \end{proof}
\end{proposition}

\subsection{Proof of \autoref{thm:pi1_divisibility}}\label{subsec:pi1_divisibility_contradiction_proof}
The argument is by contradiction, in which case $\Gamma = \pi_1X$ is infinite. Hence $\mathscr D_X$ is non-compact, since it has $|\Gamma|$ sheets.

By assumption there is a non-zero FOP invariant of the form
\begin{equation}\label{eq:k_point_invariant}
    \left\langle [\pt],\dots,[\pt],a_1,\dots,a_k \right\rangle_{A,k+r}^X = N \ne 0,
\end{equation}
where $N$ is an integer and $a_1,\dots,a_r \in H^*(X;\Z)/{\rm torsion}$. 
By \autoref{prop:evtilde_extension}, the map $\tilde \ev$ extends to a neighborhood $W$ containing $\Mbar_{0,k+r}(X,A;J)$. Let $i\colon W \to V/G$ denote the open embedding. Restriction to $W$ determines a global Kuranishi chart $(G, W, E|_W, s|_W)$ called the \emph{shrinking} of $(G,V,E,s)$.

The FOP homology class $[\Mbar_{0,k+r}(X,A;J)]^{\FOP}_*$ in principle depends on the global Kuranishi chart $(G,V,E,s)$. However, the ``shrinking invariance'' property of the FOP invariants (see  \cite[Lemma 5.9]{BX}) guarantees that the FOP homology class defined by the shrunken chart $(G,W,E|_W,s|_W)$ maps to $[\Mbar_{0,k+r}(X,A;J)]^{\FOP}_*$ under
\[
i_*\colon H_*(W;\Z) \lto H_*(V/G;\Z).
\]
Hence, by an abuse of notation, we can assume that $[\Mbar_{0,k+r}(X,A;J)]^{\FOP}_*$ for the class in $H_{\vdim}(W;\Z)$ giving the non-zero invariant in \eqref{eq:k_point_invariant}. Similarly, we continue to denote $\ev = (\ev_1,\dots,\ev_{k})$ for the evaluation map at the first $k$ marked points, restricted to $W$.

Equivalently, \eqref{eq:k_point_invariant} implies that the integral homology class 
\[
\Xi:= [\Mbar_{0,k+r}(X,A;J)]^{\FOP}_* \cap (\ev_{k+1}^*a_1\boxtimes \cdots \boxtimes \ev_{k+r}^*a_r)
\]
satisfies 
\[
\ev_* \Xi = N[X^{\times k}] \in H_{\rm top}(X^{\times k};\Z).
\] 
The lift $\widetilde\ev \colon W \to \mathscr D_X$ satisfies
\[
q \circ \tilde \ev = \ev,
\] 
where $q\colon \mathscr D_X \to X^{\times k}$ is the covering map with $|\Gamma|$ sheets. 
Therefore, we obtain
\[
q_* \widetilde \ev_* \Xi = N[X^{\times k}] \ne 0.
\] 
However, the non-compact manifold $\mathscr D_X$ has vanishing top-degree integral homology \cite[Prop. 3.29]{Hatcher}. 
Therefore $\tilde\ev_* \Xi = 0$, which is a contradiction. Hence $\Gamma = \pi_1 X$ must be finite.

It follows that  $\mathscr D_X$ is a closed manifold. Hence there is an integer $M\ne 0$ such that $\tilde\ev_* \Xi = M[\mathscr D_X]$ in $H_{\rm top}(\mathscr D_X;\Z)$. Since the degree of $q$ is $|\Gamma|$, we obtain 
\[
N[X^{\times k}] = q_* \tilde\ev_* \Xi = q_*M[\mathscr D_X] = |\Gamma|\cdot M[X^{\times k}].
\] 
Thus, $|\Gamma|$ divides $N$. This completes the proof of \autoref{thm:pi1_divisibility}. \qedhere

%%%%%%%%%%%%%%%%%%%%%%%%%%%%%%%%%%%%%%%%%%%%%%%%%%%%%%%%%%%%%%%%%%%%%%%%%
\section{Symplectic Fano hypersurfaces in \texorpdfstring{$\CP^N$}{CPN}}\label{sec:Fano_hypersurfaces}
%%%%%%%%%%%%%%%%%%%%%%%%%%%%%%%%%%%%%%%%%%%%%%%%%%%%%%%%%%%%%%%%%%%%%%%%
In this section we study rational connectedness of symplectic Fano hypersurfaces in $\CP^N$, and deduce bounds on the order of $\pi_1$ from \autoref{thm:pi1_divisibility}.

\subsection{Symplectic Fano hypersurfaces  and symplectic rational connectedness}
A symplectic manifold $(X,\omega)$ is called \emph{positive monotone} provided there exists $\kappa>0$ such that
\begin{equation}\label{eq:Fano_condition}
    c_1(TX) = \kappa [\omega] \quad \text{in} \quad H^2(X;\R).
\end{equation}
In the context of symplectic birational geometry, it is natural to weaken this condition by allowing deformations of the symplectic form. Therefore we make the definition:

\begin{definition}
    $(X,\omega)$ is called \emph{Fano} if $\omega$ is deformation equivalent to a positive monotone
    form. 
\end{definition}

In this section, we assume that $(X,\omega)$ is a symplectic Fano hypersurface in $(\CP^N, \omega_{\rm FS})$, \emph{i.e.} a real codimension two symplectic submanifold satisfying the Fano condition. (The Fubini-Study form $\omega_{\rm FS} \in \Omega^2(\CP^N)$ is normalized so that a complex line $\CP^1\subset \CP^N$ has area 1.) 
Assume that 
\[
\PD[X] = dH,
\]
where $H = [\omega_{\rm FS}] \in H^2(\CP^{n+1})$. Again, we denote the embedding by $i\colon X \to \CP^{n+1}$ and write $h = i^* H$ for the class of the symplectic form $\omega = \omega_{\rm FS}|_X$.
Write $\dim_\C X = n = N-1$. The first Chern class of $TX$ is 
\[
c_1(TX) = ((N+1) - d)h = (n+2 - d)h.
\]
We  consider arbitrary degree $d$ symplectic hypersurfaces $X \subset \CP^N$, subject to the Fano condition. We would like to find a rationally connected class $\beta \in H_2(X;\Z)$, i.e. a curve class supporting a non-zero GW invariant with two point insertions. 
In \S\ref{sec:FOP_appendix}, it is shown that genus 0 GW and FOP invariants coincide for $(X,\omega)$, by virtue of the Fano condition \eqref{eq:Fano_condition}. Hence, to apply \autoref{thm:pi1_divisibility}, it suffices to study genus 0 GW invariants of $(X,\omega)$ with at least two point insertions.

The goal of this section is to prove \autoref{prop:3pt_conic_count}, re-stated below.

\begin{theorem*}[{= \autoref{prop:3pt_conic_count}}]
    Let $X\subset \CP^N$ be a degree $d>0$ symplectic Fano hypersurface. Assume that $k := N + 2 - 2d \ge 0$. Then
    \[
    \sum_{i_*\beta = 2L} \langle \pt,\pt,h^{k+1} \rangle_{0,3,\beta}^X = d!(d-1)!.
    \]
\end{theorem*}

\subsection{Curves with local tangency constraints} 
Here, we define Gromov-Witten invariants enumerating holomorphic curves with local tangency constraints, following McDuff-Siegel \cite{McDuff_Siegel}. Holomorphic curves with tangency constraints on a global holomorphic divisor in $M$ we studied by Cieliebak-Mohnke \cite[\S6]{CM_hypersurface}. The later paper \cite{CM_lagrangian} employs $J$-holomorphic curves tangent to a local holomorphic divisor in $\CP^N$. 

\subsubsection{Contact order and normal jet evaluation maps}
Let $(M,\omega)$ be a symplectic manifold. Fix a point $p \in M$ and an $\omega$-tame almost complex structure $J$ which is integrable in a small neighborhood $U \ni p$. Let $D$ be a smooth complex codimension 1 submanifold $D \subset U$. Let $g \colon M \to \C$ be a holomorphic function such that $D = g^{-1}(0)$ and $dg(p) \ne 0$. Then $dg_p$ identifies $N_pD$ with $\C$.

% Let $B \subset \C$ be an open ball centered at $0 \in \C$, and suppose that $f\colon \C \supset B \to M$ is a $J$-holomorphic map such that $f(0) = p$. Using coordinates $z = s+it$ on $\C$, we define $\partial_z := \tfrac{1}{2}(\partial_s - i \partial_t)$.

\begin{definition}\label{def:tangency_order}
    Let $\Sigma$ be a Riemann surface equipped with holomorphic coordinates $z = s+it$ centered $z_0 \in \Sigma$.  A $J$-holomorphic map $u\colon \Sigma \to M$ with $f(z_0) = p$ has \emph{tangency order $m$} (or equivalently \emph{contact order $m+1$}) to $(D,p)$ at $z_0$ provided
    \[
    (g\circ f)'(0) = \cdots = (g \circ f)^{(m)}(0) = 0.
    \] 
    This vanishing condition is independent of the choice of local defining function $g$, and the choice of coordinates $z=s+it$ on $\Sigma$.
    The \emph{contact order} of $u$ at $p$ is the maximal $m$ such that $u$ is tangent to $D \ni p$ to order $m-1$. The contact order is denoted $\ord(u,D;z)$.
\end{definition}

% To identify the orientation on $\M_{X,1}(p,q)$ we explicitly describe the jet constraint and its linearization.
% Recall that the local divisors $D_p$ and $D_q$ are cut out by local defining functions $g_p \colon U_p \to \C$ and $g_q \colon U_q \to \C$, respectively. 

% Let $\Sigma$ be a Riemann surface with holomorphic coordinate $z = s+it$ centered at $z_0\in \Sigma$.
\begin{definition}\label{def:normal_jet}
    Suppose that $f\colon \Sigma \to M$ is a $J$-holomorphic map tangent to order $m-1$ to $D$ at $p \in M$. We define the \emph{$m$-jet normal to $D$ of $f$ at 0} as the normal vector
    \[
    j^m_D f(z_0) := (dg|_{N_pD})\inv (g\circ f)^{(r)}(0) \in N_p D. 
    \]
\end{definition}
This vector $j^m_D f(z_0)$ does not depend on the local defining function $g$. Indeed, suppose $\tilde g = h g$ is another local defining function for $D$, where $h \colon \C \to \C$ satisfies $h(p) \ne 0$. Then since $(g\circ f)^{(r)}(0) = 0$ for $k<r$, the Leibniz rule implies $(\tilde g \circ f)^{(r)} (0) = h(p) (g \circ f)^{(r)}(0)$. Moreover, $d\tilde g = h (p) d g$ since $g(p) = 0$. Thus $j^m_Df(z_0)$ is well-defined as an element of $(T_0^*\Sigma)^{\otimes m} \otimes N_pD$.

Furthermore, $j^m_Df(z_0)$ is defined whenever $j^1_Df(z_0) = \cdots =j^{m-1}_Df(z_0) = 0$, and this vanishing condition is equivalent to $f$ being tangent to order $m-1$ to $D$ at $p$.

% For $h\colon \Sigma \to \C$ a holomorphic function and holomorphic coordinates $z = s+it$ centered at $z_0 \in \Sigma$, we denote by $P^k_{z_0}(h) := (h^{(r)}(0)/r!)^k_{r=0}$ the $k+1$ tuple of Taylor coefficients of $h$ of order $\le k$ at $z_0$. Choose local coordinates $x_p$ and $x_q$ on the hypersurface $X$, centered at $p$ and $q$ respectively. Therefore $(x_p, g_p)$  (resp. $(x_q,g_q)$) are local coordinates on $M$ at $p$ (resp. $q$).  {\color{red} Haven't specified what the two points are yet. }

\subsubsection{Moduli spaces with local tangency constraints} 
For $1 \le i \le k$, fix points $p_i \in M$, disjoint open balls $U_i \ni p_i$, and local holomorphic divisors $D_i \subset U_i$. Write $D := \cup_i D_i$ for this collection of local holomorphic divisors.

\begin{definition}
    $\mathcal J_D$ is defined as the space of $\omega$-tame almost complex structures on $M$ which are integrable on $\cup_i U_i$, and for which $D$ is a holomorphic divisor. 
\end{definition}

\begin{notation}
    We let $\alpha = (\alpha_1,\dots,\alpha_k)$ denote a $k$-tuple of non-negative integers. 
\end{notation}
% Let $J$ be an $\omega$-tame almost complex structure belonging to $\mathcal J_D :=  \mathcal J_{D_1} \cap \cdots \cap \mathcal J_{D_k}$. 

If $(M,\omega)$ is a closed symplectic manifold, we let $\mathcal B^{k,p}_M:= W^{k,p}(S^2, M)$ denote the collection of maps $S^2 \to M$ of Sobolev class $W^{k,p}$, where $k \ge 1$ is an integer and $p>1$ is a real number such that $k-2/p>\max\{m_i\} +1$. 
Let $\mathcal E_M:= \mathcal E^{k-1,p}_M$ be the Banach bundle whose fiber at $f$ is given by
\[
(\mathcal E_M)_f := W^{k-1,p}(\Sigma , \Omega^{0,1}(f^*TM)).
\]
If $J \colon TM \to TM$ is an almost complex structure, the Cauchy-Riemann operator $f \mapsto \overline{\partial}_J f$ defines a smooth section of $\mathcal E_M$. The linearization of this section at $f$ is denoted 
\[
D_{f}^M := D^M_{J,f} \colon T_f \mathcal B_M \lto  (\mathcal E_M)_f.
\]
The condition $k-2/p>\max\{m_i\} +1$ ensures that derivatives of order $\le \max \{m_j\}$ in $f \in\mathcal B^{k,p}_M$ are continuous by the Sobolev embedding theorem.
Thus, given a $k$-tuple of distinct points $\mathbf z = (z_1,\dots,z_k)$ in $S^2$, we can define the evaluation of $f$ at $\mathbf z$, as well as normal jet evaluation maps:

\begin{definition}
    Suppose that $f(z_j) = p_j$ and $r$ is an integer such that $1 \le r \le \alpha_j$. 
    We inductively define the \emph{normal $r$-jet evaluation map at $p_j$} on the locus where $j^1_{D_j} \ev_j = \cdots =j^{r-1}_{D_j}\ev_j=0$ by
    \[
    j^r_{D_j} \ev_j \colon \mathcal B_M^{k,p} \lto ND, \quad f\longmapsto j^r_{D_j}f(z_j).
    \]
    % where $j^0_{D_j}\ev_j$ is by definition the evaluation map $\ev_j \colon z_j \mapsto f(z_j)$. 
\end{definition}

\begin{notation}\label{def:combined_normal_jets}
    When $\alpha = (\alpha_1,\dots,\alpha_k)$, we denote by $j^\alpha_D\ev$ the direct sum of the normal $r$-jet evaluation maps $j^r_{D_j}$ running over $0 \le r \le \alpha_j$ and $1 \le j \le k$. (Here, as always, $j^{r}_{D_j} \ev_j$ is only defined on the locus where $j^{r-1}_{D_j} \ev_j$ vanishes.) The codomain of $j^\alpha_D\ev$, denoted $F^\alpha$, is a finite-dimensional complex vector space of dimension $\sum_{j} \alpha_j$.
\end{notation}

The \emph{universal moduli space} of simple $\mathcal J_D$-holomorphic maps to $M$ is defined as 
\[
\tilde \M^s_{\bf z}(\mathcal J_D) := \{ (f,J) \in \mathcal B_M^{k,p} \times \mathcal J_D \mid \overline{\partial}_J f = 0, \, f \text{ is simple}\}.
\]
According to \cite[Lemma 6.5]{CM_hypersurface}, $\tilde \M^s_{\bf z}(\mathcal J_D)$ is a smooth Banach manifold and 
\[
\tilde \M^{s,\alpha}_{\bf z}(\mathcal J_D):= \{ (f,J) \in \mathcal B_M^{k,p} \times \mathcal J_D \mid \overline{\partial}_J f = 0, \, f \text{ is simple, and } j^{\alpha_j}_{D_j}\ev_j f =0 \text{ for all }j\}.
\]
is a Banach submanifold cut out transversely by the normal jet evaluation maps $j^r_{D_j}\ev_j$, for $0 \le r \le \alpha_j$. 
Letting the marked points ${\bf z} \in (S^2)^{\times k} \setminus {\rm diagonals}$ vary, and dividing by automorphisms ${\rm PGL}_2(\C)$ preserving the marked points, we can define unparametrized versions of these moduli spaces, denoted $\M^{s,\alpha}(\mathcal J_D)$. 
Note that jet vanishing conditions are independent of the holomorphic coordinates on a Riemann surface, so this ${\rm PGL}_2(\C)$ action is defined.

\begin{definition}[McDuff-Siegel]\label{def:MS_invariant}
    For $J \in \mathcal J_D$, let $\M_{M,A}^{s,\alpha}(J)$ denote the moduli space of simple $J$-holomorphic rational curves in $M$, modulo domain automorphisms, in the homology class $A \in H_2(M;\Z)$ which are tangent to $(D_i,p_i)$ to order \emph{at least} $\alpha_i - 1$ at marked points $z_i$, for $i=1,\dots,k$. Likewise, $\M_{M,A,r}^{s,\alpha}(J)$ denotes the moduli space of such maps equipped with $r \ge 0$ additional marked points. 
\end{definition}

\begin{remark}
    The point constraints $p_1,\dots,p_k$ cut down the expected dimension of the space of $k$-pointed rational curves by $2kn$. The contact conditions cut down the dimension by $2 \sum_{i=1}^k(m_i-1)$, since $\alpha_i-1$ Taylor coefficients at $p_i$ are required to vanish by \autoref{def:tangency_order}.
\end{remark}

\begin{example}\label{ex:vdim_2_tangencies_CPN}
    Suppose that $(M,\omega) = (\CP^N, \omega_{\rm FS})$. With $L \in H_2(\CP^N;\Z)$ the line class, take $A=2L$ and $\alpha = (\alpha_1,\alpha_2)$. The expected dimension of $\M_{\CP^N,2L}^{s,\alpha}(J)$ is:
    \begin{align}
         &   2(N-3) + 2\langle c_1(T\CP^N), A\rangle  +2(2-2N) - 2(\alpha_1+\alpha_2-2)\\ 
        &= 2(N+1) - 2(\alpha_1+\alpha_2-2). \label{eq:vim_in_CP^N}
    \end{align}
\end{example}

\begin{example}\label{ex:vdim_in_X}
    Let $i\colon X\mono \CP^N$ be a degree $d$ symplectic Fano hypersurface. 
    Let $A \in H_2(X;\Z)$ satisfy $i_*A = 2L$ in $\CP^N$. 
    Let $r=2$. Assume $p_1, p_2$ are points in $X$.
    Let $J_X$ be an $\omega$-compatible almost complex structure on $X$, integrable near $p_1$ and $p_1$.
    Take contact orders $(0,0)$ at $p_1,p_2$, i.e. consider curves in $X$ passing through $p_1$ and $p_2$. 
    The expected dimension of $\M^{s,(0,0)}_{X,A}(J_X)$ is
    \begin{align}
        & 2(\dim_{\C} X - 3) + 2\langle c_1(TX), A\rangle - 4\dim_{\C}X \\\
        &=2(N+1) - 2(2d-1). \label{eq:vdim_in_X}
    \end{align}
    Returning to \autoref{ex:vdim_2_tangencies_CPN}, by choosing contact orders $\alpha:= (d,d+1)$ on $\CP^N$ we obtain
    \[
    \vdim \M_{\CP^N,2L}^{s,(d,d+1)}(J) = \vdim \M^{s,(0,0)}_{X,A}(J_X).
    \]
\end{example}

\subsubsection{McDuff-Siegel invariants}
% Here we review the definition of Gromov-Witten invariants with local tangency constraints, introduced by McDuff-Siegel \cite[\S2.2]{McDuff_Siegel}. 

Using the notion of a pseudocycle \cite{McDuff_Salamon}, the moduli spaces in \autoref{def:MS_invariant} give rise to Gromov-Witten type invariants when the manifold $(M,\omega)$ is semipositive.

\begin{definition}\label{def:pseudocycle}
    Let $V$ be a smooth, oriented $d$-manifold. A smooth map $f\colon V\to N$ is a \emph{$d$-dimensional pseudocycle} if $\overline{f(V)}$ is compact and the limit set
    \[
    \Omega_f := \bigcap_{K \subset V \text{ compact }} \overline{f(V \setminus K)}
    \] 
    has dimension at most $d-2$ in $N$. (That is, $\Omega_f$ is contained in the image of a smooth map $W \to N$, where $\dim W \le d-2$.) Two $d$-dimensional pseudocycles $f_i\colon V_i \to N$ are \emph{bordant} if there is a smooth, oriented $(d+1)$-manifold $P$ with oriented boundary $V_{2} \sqcup -V_1$, and a smooth map $F \colon P \to N$ such that $\dim \Omega_F \le d-1$ and  $F|_{V_i} = f_i$. 
\end{definition}

For a fixed collection of points $p_1,\dots, p_k \in M$, McDuff-Siegel establish transversality for the moduli space of simple maps, based on prior results of Cieliebak-Mohnke (\cite[Prop. 6.9]{CM_hypersurface} and \cite[Proposition 3.1]{CM_lagrangian}). 

For a given contact profile $\alpha$, universal moduli space $\M^{s,\alpha}(\mathcal J_D)$ is equipped with projection maps
\[
\pi_\alpha \colon \M^{s,\alpha}(\mathcal J_D) \lto \mathcal J_D.
\] 
Define $\mathcal J^{\rm CM}_D \subset \mathcal J_D$ as the set of regular values of all the $\pi_\alpha$. By the Sard-Smale theorem, $\mathcal J^{\rm CM}_D$ is a Baire subset.

\begin{proposition}[{McDuff-Siegel \cite[\S2]{McDuff_Siegel}}]\label{prop:McDuff-Siegel_main_result}
	Let $(M,\omega)$ be a semipositive symplectic manifold of dimension $2n$. Then there exists a Baire subset $\mathcal J^{\rm CM}_D \subset \mathcal J_D$ of $\omega$-compatible almost complex structures $J$ with the following properties:
	\begin{itemize}
		\item $\M_{M,A,r}^{s,\alpha}(J)$ is a smooth oriented manifold of real dimension
		\begin{equation}\label{eq:tangency_dimension}
		    2(n-3) + 2 \langle c_1(TM) ,A\rangle  + k(2-2n) - 2\sum_{j=1}^k(\alpha_j-1).
		\end{equation}
		\item The evaluation map 
		\[
		\ev \colon \M_{M,A,r}^{s,\alpha}(J) \lto M^{\times r}
		\] 
        at the $r$ free marked points
		defines a pseudocycle whose dimension is given by \eqref{eq:tangency_dimension}. The bordism class of $\ev$ is independent of the points $p_i$, neighborhood $U = \cup_i U_i$, and local holomorphic divisor $D = \cup_i D_i$.
	\end{itemize}
\end{proposition}

The moduli spaces $\M_{M,A,r}^{s,\alpha}(J)$ admit a forgetful map to $\Mbar_{M,A,k+r}(J)$, given by forgetting the tangency orders.
We define the compactification $\Mbar_{M,A,r}^{s,\alpha}(J)$ of $\M_{M,A,r}^{s,\alpha}(J)$ as its closure in the (compact) space of stable maps $\Mbar_{M,A,k+r}(J)$.

Given a $d$-dimensional pseudocycle $f$ in a manifold $N$, there exists a class in $H_d(N;\Z)$ uniquely associated to the bordism class of $f$ \cites{Schwarz}{Zinger}; for further discussion, see \S\ref{sub:pseudocycles_and_integral_homology_classes}.

\begin{definition}[{McDuff-Siegel \cite[\S2.2]{McDuff_Siegel}}]\label{def:MS_invariants}
	The pseudocycle in \autoref{prop:McDuff-Siegel_main_result} defines an integral homology class
	\[
	[\M_{M,A,r}^{s,\alpha}(J)] \in H_{\vdim}(M^{\times r};\Z),
	\] 
    where $\vdim := \eqref{eq:tangency_dimension}$ is the expected dimension.
	Let $a_,\dots,a_k \in H^*(M;\Z)$ be cohomology classes whose degrees sum to $\vdim + 2r$. Define the \emph{Gromov-Witten invariants with local tangency profile $\alpha$} to be the integers
	\[
	\GW_{M,A}^\alpha( a_1,\dots,a_r) := (\pi_1^* a_1 \cup\dots \cup \pi_k^* a_r)[\M_{M,A,r}^{s,\alpha}(J)].
	\] 
\end{definition}

By \cite[Proposition 2.2.2]{McDuff_Siegel}, the integers $\GW_{M,A}^\alpha( a_1,\dots,a_r) $ are deformation invariants of $(M,\omega)$ through semipositive forms. 
One subtle point in \autoref{def:MS_invariants} is the almost complex structure $J \in \mathcal J^{\rm CM}_D$, as illustrated by the next example.

\begin{example}\label{ex:choice_of_J}
    Consider a complex line $X:= \CP^1$, viewed as a symplectic hypersurface inside $\CP^2$. 
    For a point $p \in X$, let $D_p$ be the local divisor defined by intersecting $X$ with a small open ball $U_p \ni p$ in $\CP^2$.
    McDuff-Siegel \cite[Table 5.1]{McDuff_Siegel} compute 
    \begin{equation}\label{eq:MS_count_CP2}
        \GW_{\CP^2, 2L}^{(5)} = 1.
    \end{equation}
    On the other hand, there are \emph{no} simple $J_0$-holomorphic curves in the class $2L$ (conics) with contact order 5 to $X$, where $J_0$ is the standard complex structure on $\CP^2$. Note that $J_0 \in \mathcal J_D$ by definition, but we claim that $J_0 \not \in \mathcal J^{\rm CM}_D$. A simple conic $u\colon \CP^1 \to \CP^2$ not contained in $X$ has $[u]\cdot [X] = 2$ by B\'ezout's theorem. Since $u$ must have contact order at least $5$ with $X$, it is contained in $X$, in which case it is a double cover $\CP^1$, hence is not simple. So the moduli space $\M^{s,(5)}_{\CP^2,2L}(J_0)$ is empty. In particular, it is transversely cut out. The pseudocycle associated to this moduli space is therefore zero.
    Hence, by \eqref{eq:MS_count_CP2}, $J_0$ cannot belong to $\mathcal J_D^{\rm CM}$.
    %Before adding the $p$ constraint the moduli space has expected dimension $\vdim_{\C} = (\dim_{\C} X - 3) + c_1(2L) +1=6$.
\end{example}

Heuristically, $J_0$ can fail to belong to $\mathcal J^{\rm CM}_D$ when $J_0$-holomorphic curves are contained entirely in a complex hypersurface $X$, and there are insufficient normal deformations of a $J_0$-holomorphic curve to make the normal jet evaluation maps transverse. This idea will be made precise below.

% \begin{example}
%     The failure of $J_0$ belonging to $\mathcal J_D$ can be understood more concretely as follows. In $\CP^N$, Cieliebak-Mohnke \cite[Proposition 3.4]{CM_lagrangian} calculate $\GW_{\CP^4,L}(\mathcal T^4 p) = (4-1)! = 6$.
%     If $u\colon \CP^1 \to \CP^N$ is a simple $J_0$-holomorphic map in the class $eL \in H_2(\CP^N;\Z)$, positivity of intersections forces $u$ to lie in $X$ whenever the contact orders to $X$ exceed $e \cdot \deg(X)$ (see \autoref{lem:containment} below). Suppose $e=1$ and $\deg(X)>1$. Suppose $p \in X$. Then $u$ is contained in $X$. 
% \end{example}

\begin{remark}[{cf. \cite[Remark 1.2.3 and \S2.4]{McDuff_Siegel}}]
    The McDuff-Siegel invariants generally differ from both stationary descendant GW invariants and GW invariants relative to a global divisor in $M$. However, as we show in remainder of this section, when $M = \CP^N$ and $X \subset M$ is a symplectic Fano hypersurface, we can relate an appropriately chosen McDuff-Siegel invariant of $M$ with a GW invariant of the hypersurface $X$. Compare with \autoref{ex:vdim_2_tangencies_CPN} and \autoref{ex:vdim_in_X}.
\end{remark}

\subsection{The bijection: simple conics in \texorpdfstring{$X$}{X} versus balanced conics in \texorpdfstring{$\CP^N$}{CPn}} 
Let $M:= \CP^N$.
For the rest of this section, we assume that $i\colon X \mono \CP^N$ is a degree $d$ symplectic Fano hypersurface such that $N+2 - 2d \ge 0$. As noted in \autoref{ex:vdim_in_X} and \autoref{ex:vdim_2_tangencies_CPN}, conics in $\CP^N$ with contact profile $\alpha = (d,d+1)$ have the same expected dimension as conics in $X$ with contact profile $(0,0)$. We call conics with this tangency profile $d$-\emph{balanced}. 

The following elementary intersection-positivity lemma implies that balanced conics in $\CP^N$ are contained in the hypersurface $X$, as their name suggests. 
A similar observation was made already for uniruled classes in \autoref{cor:McDuff_LiRuan_SRC}, and by Hind \cite{Hind} in his study of low-degree symplectic hypersurfaces in $\CP^3$. 

\begin{lemma}\label{lem:containment}
    Suppose that $J$ is an almost complex structure on $M$ satisfying $J(TX) = TX$, and $p_1,\dots,p_k$ are distinct points in $X$. Let $u\colon (\Sigma,j) \to (M,J)$ be a $J$-holomorphic curve such that $u_*[\CP^1] = eL$ in $H_2(M;\Z)$, with contact profile $\alpha = (\alpha_1,\dots,\alpha_k)$ at $i(p_1),\dots,i(p_k) \in M$. If 
    \[
    \sum_{j=1}^k \alpha_j > de =  [X]\cdot u_*[\CP^1] ,
    \]
    then $u(\CP^1)$ is contained in $X$. 
    \begin{proof}
        For the sake of contradiction, assume that $u(\Sigma) \not \subset X$.
        Since $(X, J|_X)$ is an almost complex submanifold of $(M,J)$, the intersection number of a non-constant $J$-holomorphic map $u\colon (\Sigma,j) \to (M,J)$ with $X$ is positive. In fact, by \cite[Proposition 7.1]{CM_hypersurface}, $u\inv(X)$ is finite, and each $z \in u\inv(X)$ contributes $\ord(u,X;z) \ge 0$ to the intersection number of $u$ with $X$. 

        By assumption, for $1 \le j \le k$, there are points $z_j \in u\inv(X)$ mapping to $i(p_j)$ under $u$, and each $z_j$ contributes $m_j$ to the intersection number of $u$ with $X$. Hence, 
        \[
        [X]\cdot u_*[\CP^1] \ge \sum_{j=1}^k m_j > de =[X] \cdot u_*[\CP^1] \cdot.
        \]
        which is a contradiction.
    \end{proof}
\end{lemma}

We use this lemma (with $k=2$) to define a bijection between the moduli spaces compared in \autoref{ex:vdim_2_tangencies_CPN} and \autoref{ex:vdim_in_X}.
First we fix the setup. 

\subsubsection{Almost complex structures adapted to \texorpdfstring{$X$}{X}}
Choose distinct points $p_1,p_2 \in X$ such that $i(p_1),i(p_2)$ are contained in disjoint open balls $U_1,U_2 \subset M$. Fix an integrable almost complex structure $J_0$ on $U = U_1 \cup U_2$. 
For $j=1,2$, assume that the local divisors $X \cap U_j =: D_j$ are $J_0$-holomorphic and cut out by smooth functions $g_j \colon U_j \to \C$. 

\begin{definition}\label{def:adapted_ACS_pair}
    The space of $\omega$-tame almost complex structures on $X$ which agree with $J_0$ on $D \subset X$ is denoted $\mathcal J_0(X)$. Given $J_X \in \mathcal J_0(X)$, we denote by $\tilde J_X$ its extension to an element of $\mathcal J_D = \mathcal J_D(M)$. 
\end{definition}

% Choose an almost complex structure $J \in \mathcal J_{\{D_i\}}(M)$ which restricts to an almost complex structure $J_X$ on $X$ which is tamed by $\omega$. We call such an almost complex structure $J$ \emph{adapted} to the hypersurface $X$ and the local tangency constraints at $i(p_1), i(p_2) \in M$. The space of adapted almost complex structures $\mathcal J_{\rm ad}(M)$ is clearly non-empty. Moreover, given an $\omega$-tame almost complex structure $J_X$ on $X$, which agrees with the given integrable structure on $D_1 \cup D_2$, there exists $J\in \mathcal J_{\rm ad}(M)$ such that $J|_X = J_X$. 

\begin{definition}
    Suppose that $B \in H_2(X;\Z)$ is a spherical homology class such that $i_*B = 2L$ in $H_2(M;\Z)$. For $J_X \in \mathcal J_0(X)$, we define
    \[
    \mathcal M_X(J_X) := \bigsqcup_{i_*B = 2L} \M^{s,(0,0)}_{X,B,1}(J_X).
    \]
    In other words, $\M_X(J_X)$ is the moduli space of simple conics in $X$ passing through the $p_1,p_2$, equipped with an additional marked point. We let $\ev_X\colon \M_X(J_X) \to X$ denote the evaluation map at this marked point. 
\end{definition}

\begin{definition}
    Give $\tilde J_X \in \mathcal J_D$ extending $J_X$, we define the moduli space of \emph{balanced conics in $M$} as
    \begin{equation}\label{eq:2pt_tangency_moduli_defn}
    \M^{d,d+1}_M(\tilde J_X) := \M^{s,(d,d+1)}_{M,2L,1}(\tilde J_X).  
    \end{equation}
    We let $\ev_M \colon \M^{d,d+1}_M(\tilde J_X) \to M$ denote the evaluation map at the free marked point. 
\end{definition}

\begin{lemma}\label{lem:i_sharp_bijection}
    The inclusion $i\colon X \mono M$ induces a bijection of sets
    \[
    i_\# \colon \mathcal M_X(J_X) \xrightarrow[]{\cong} \M^{d,d+1}_M(\tilde J_X).
    \]
    \begin{proof}
        The map $i_\#$ is defined as follows.
        Since $\tilde J_X$ extends $J_X$, the inclusion map $i\colon X\mono M$ is pseudoholomorphic. Therefore a $J_X$-holomorphic map $u$ in $X$ defines a $\tilde J_X$-holomorphic map $i\circ u$ in $M$. Since $i\circ u$ is contained in $X$, it is tangent to infinite order to $D = D_1 \cup D_2$ at $p_1, p_2$. Hence, $i\circ u$ defines an element of the moduli space \eqref{eq:2pt_tangency_moduli_defn}. 

        To see that $i_\#$ is a bijection, we apply \autoref{lem:containment} to the class $2L \in H_2(M;\Z)$ and $\alpha = (d,d+1)$. Hence all elements of $\M^{d,d+1}_M(\tilde J_X)$ lie in the image of $i_\#$. The map $i_\#$ is injective because $i$ is an embedding.
	\end{proof}
\end{lemma}

\subsection{Transversality in \texorpdfstring{$X$}{X} versus \texorpdfstring{$\CP^N$}{CPN}}\label{subsec:transversality}
Recall from \autoref{ex:vdim_in_X} and \autoref{ex:vdim_2_tangencies_CPN} that the moduli spaces $\M_X(J_X)$ and $\M^{d,d+1}_M(\tilde J_X)$ have the same expected dimension.
Our goal is to find a pair $(J_X, \tilde J_X)$ from \autoref{def:adapted_ACS_pair} such that 
\begin{enumerate}
    \item the moduli spaces $\M_X(J_X)$ and $\M^{d,d+1}_M(\tilde J_X)$ are simultaneously regular, and 
    \item the linearization of the sections $\mathfrak s_X$ and $\mathfrak s_M$ defining these two moduli spaces have consistently oriented determinant lines. 
\end{enumerate}
We prove (1) in this subsection.
% Given a pair $(J_X, \tilde J_X)$, we fix a splitting $\sigma\colon NX \to i^*TM$ of the short exact sequence
% \[
% 0 \lto TX \xrightarrow[]{di} i^*TM \xrightarrow[]{\pr_{NX}} NX \lto 0
% \]
% such that $\pr_{NX}$ is pseudoholomorphic, where $NX$ is given the complex structure induced by the pair $(J_X, \tilde J_X)$.
% This understood, we fix an identification $i^*TM \cong TX \oplus NX$ of complex vector bundles. 

\subsubsection{Cauchy-Riemann operators}
If $E \to \Sigma$ is a complex vector bundle, recall that a \emph{real Cauchy-Riemann operator} (or \emph{generalized Cauchy-Riemann operator}) is an $\R$-linear differential operator $D\colon \Gamma(\Sigma, E) \to \Omega^{0,1}(\Sigma,E)$ satisfying $D(hs) = s \otimes_{\C} \overline{\partial} h + h \cdot Ds$ for $s \in \Gamma(\Sigma,E)$ and $h \in C^{\infty}(\Sigma,\R)$.
According to \cite[\S3]{McDuff_Salamon} the linearization $D_f^M=D^M_{J,f}$ of $\overline{\partial}_J\colon \mathcal B_M \to \E_M$ at a map $f \colon \mathcal B_M$ defines a real Cauchy-Riemann operator.

For the hypersurface $X \subset M$, the two Cauchy-Riemann operators are related as follows. 
Let $i\colon (X,J_X ) \to (M,\tilde J_X)$ denote the pseudoholomorphic embedding, and identify $TX$ with $di(TX)$. We fix a $\tilde J_X$-Hermitian metric $g$ on $TM|_X$, and identify the normal bundle $NX$ with the $g$-orthogonal complement of $TX$. Then $NX = (TX)^\perp$ inherits a complex structure from $\tilde J_X$. Furthermore, the tangent and normal projections, $\pi_T\colon TM|_X \to TX$ and $\pi_N\colon TM|_X \to NX$, commute with $\tilde J_X$.

\begin{definition}
    Let $u\colon (\Sigma,j_\Sigma) \to (X,J_X)$ be a holomorphic map.     
    Write
    \[
    D := D^M_{\tilde J_X,i\circ u}
    \]
    for its linearization in $M$ at $\tilde J_X$. Let $\nu \in \Gamma(u^*NX)$, which we have identified with a section of $(i\circ u)^*TM$. Define the \emph{normal component of $D$} as the operator
    \[
    D^N_u \nu := \pi_N(D \nu) \in \Omega^{0,1}(\Sigma, u^*NX).
    \]
\end{definition}

\begin{proposition}\label{prop:CR_splitting}
    For sections $\eta \in \Gamma(\Sigma, u^*TX)$ and $\nu\in \Gamma(\Sigma,u^*NX)$, 
    \begin{equation}\label{eq:CR_blocks}
        D(\eta + \nu) = D^X_u\eta + B_u \nu + D^N_u \nu 
    \end{equation}
    where $B_u \nu := \pi_T(D\nu)$ is a zeroth-order real operator valued in $\Omega^{0,1}(\Sigma, u^*TX)$. Moreover, $D^N_u$ defines a real Cauchy-Riemann operator, and $B_u$ defines a real bundle map. 
    % In particular, for every $\xi \in \Gamma(\Sigma, (i\circ u)^*TM)$, we have $\pi_N(D\xi) = D^N_u(\pi_N\xi)$.
    \begin{proof}
        The decomposition \eqref{eq:CR_blocks} follows if we can show that $D\eta$ has no normal component. In other words, under our identification of $TX$ with $di(TX) \subset TM$, it suffices to prove that $D(di \, \eta) = di( D^X_u\eta)$.
        Pick arbitrary connections $\nabla^X$ on $TX$ and $\nabla^M$ on $TM$, and write $\nabla$ for the induced connection on bundle maps $TX \to TM$.
        Suppose that $v_t$ is a variation of $u$ with derivative $ \frac{d}{dt}v_t|_{t=0}=\eta \in \Gamma(\Sigma, u^*TX)$. Then $D(di\, \eta)$ is, by definition of the linerization in $M$, computed using $\nabla^M$:
        \begin{align*}
            D(i_*\eta) &:= D^M_{\tilde J_X,i\circ u}(di \, \eta)& \\
            &:= \nabla^M_t ((\overline{\partial}_{\tilde J_X} (i\circ v_t))|_{t=0}& \\ 
            &= \nabla^M_t (di \, \overline{\partial}_{J_X} v_t)|_{t=0}&\text{(since $i$ is pseudoholomorphic)} \\
            &= (\nabla_{\eta}di)\overline{\partial}_{J_X}u + di \nabla^X_t(\overline{\partial}_{J_X}v_t)|_{t=0} \\ 
            &= di \nabla^X_t(\overline{\partial}_{J_X}v_t)|_{t=0} & \text{(since $\overline{\partial}_{J_X}u = 0$)} \\ 
            &=: di D^X_u(\eta).
        \end{align*}
        This proves \eqref{eq:CR_blocks}.
        The Leibniz rule for $D^N_u$ follows from the Leibniz rule for $D$ after applying $\pi^N$ to \eqref{eq:CR_blocks}, as does linearity of $B_u$ over $C^\infty(\Sigma, \R)$.
    \end{proof}
\end{proposition}

Before dividing by the reparametrization action, the moduli space $\M_X(J_X)$ is defined as the preimage of $(0,p_1,p_2) \in \mathcal E_X \times X \times X$ under the map
\[
\tilde {\mathfrak s}_X \colon \mathcal B_X \lto \mathcal E_X \times X \times X :\quad u\longmapsto (\overline{\partial}_{J_X}u, \ev_{X,1}(u), \ev_{X,2}(u)).
\]
(Here we have suppressed marked points $z_1,z_2$ on the domain of $u \in \mathcal B_X$.) The linearization of $\tilde{\mathfrak s}_X$ at $u \in \mathcal B_X$ is given by 
\begin{equation}\label{eq:tilde_s_linearization}
    W^{k-1,p}(S^2, u^*TX) \ni \eta \longmapsto (D^X_u \eta, \eta(z_1), \eta(z_2)).
\end{equation}
To furnish a comparison with $\M^{d,d+1}_M(\tilde J_X)$, write $F\cong \C^{2d-1}$ for the codomain of the normal jet operator $\mathfrak j:= j^{(d,d+1)}_D\ev$. Then, before dividing by reparametrizations, $\M^{d,d+1}_M(\tilde J_X)$ is cut out by
\begin{equation}\label{eq:M_section}
    \mathfrak s_M \colon \mathcal B_M \lto \mathcal E_M \times M\times M \times F : \quad f \longmapsto (\overline{\partial}_{\tilde J_X} f, \ev_{M,1}(f), \ev_{M,2}(f), \mathfrak j(f)).
\end{equation}
Now, the identification of $TX$ with $di(TX) \subset TM$ gives a fiberwise identification of $\mathcal E_M$ with $\mathcal E_X \oplus \mathcal E_N$, where $(\mathcal E_N)_f:= W^{k-1,p}(S^2, \Omega^{0,1}(f^*NX))$. Consequently, the zero locus of $\tilde{\mathfrak s}_X$ is identical to the zero locus of
\begin{align}\label{eq:X_section}
    \mathfrak s_X \colon \mathcal B_X &\lto \mathcal E_M \times M\times M \times F \\
     u &\longmapsto (\overline{\partial}_{\tilde J_X}(i \circ u), \ev_{M,1}(i \circ u), \ev_{M,2}(i\circ u), 0).
\end{align}
Indeed, since $i$ is pseudoholomorphic, the $\mathcal E_M$-component of $\mathfrak s_M$ is 
\[
\overline{\partial}_{\tilde J_X}(i \circ u) = di \, \overline{\partial}_{J_X} u ,
\]
which is identified with $\overline{\partial}_{J_X}u$. 
% The linearizations of $\mathfrak s_X$ and $\mathfrak s_M$ are related by \autoref{prop:CR_splitting}. 
Computing the linearization of $\mathfrak s_X$ requires the following observation.

\begin{lemma}\label{lem:jet_derivative}
    Let $D \subset M$ be a local holomorphic divisor contained in $X$.
    Suppose $J \in \mathcal J_D$, $p \in M$,  and $f \colon \Sigma \to M$ is a $J$-holomorphic curve such that $f(\Sigma) \subset X$ and $f(z_0) = p$. Then the linearization of 
    \[
    j^m_D \colon \mathcal B_M^{k,p} \lto \C
    \]
    at the map $f$ is given by 
    \begin{align*}
        dj^m_D(f) \colon T_f \mathcal B^{k,p}_M &\lto \C \\
        \xi = \eta + \nu &\longmapsto (dg|_{N_pD})\inv (dg \circ \nu)^{(m)}(z_0),
    \end{align*}
    where $\xi \in W^{k-1,p}(\Sigma, f^*TM)$ has components $\eta \in  W^{k-1,p}(\Sigma, f^*TX)$, $\nu \in  W^{k-1,p}(\Sigma, f^*NX)$, and $\xi(z_0) = 0$. In particular, $dj^m_D$ only depends on the component $\nu$. 
    \begin{proof}
        Let $z = s+it$ denote local coordinates on $\Sigma$ centered at $z_0$. 
        Let $f_t$ be a variation of $f$ satisfying $f_t(z_0) = p$ with derivative $df_t/dt|_{t=0} = \xi$. So $\xi(z_0) = 0$. Then $j^m_D(f_t)$ is defined for all $t$, and
        \begin{align*}
            dj^m_D(f)\xi &= \frac{d}{dt}\Big\vert_{t=0} (dg_p)\inv  \partial^r_z|_{z=0} (g\circ f_t) \\ 
            & = (dg_p)\inv\partial^r_z |_{z=0}\frac{d}{dt}\Big\vert_{t=0} (g\circ f_t) \\
            &= (dg_p)\inv\partial^r_z |_{z=0} dg(\xi),
        \end{align*}
        using the boundedness of evaluation of derivatives $W^{k,p}(\Sigma, \C) \to \C$. Now, since $f(\Sigma) \subset X$ we use the identification of $TM|_X$ with $TX \oplus NX$ along the image of $f$. In particular, since $dg$ annihilates vector tangent to $D \subset X$, we have $dg_{f(z)}\eta(z) = 0$ whenever $f(z) \in D$. Hence $dj^m_D(f) \xi$ only depends on the normal component $\nu \in  W^{k-1,p}(\Sigma, f^*NX)$ of $\xi$.
    \end{proof}
\end{lemma}

\begin{definition}
    Let $\mathfrak D_X$ and $\mathfrak D_M$ denote the linearizations of $\mathfrak s_X$ and $\mathfrak s_M$, respectively. We also define $\mathfrak L$ to be the linearization of the normal jet evaluation map $\mathfrak j$. 
\end{definition}

\begin{proposition}\label{prop:linearization_comparison}
    Let $u\colon S^2 \to X$ be a $J_X$-holomorphic map, $\eta \in T_u \mathcal B_X$, and $\nu \in W^{k-1,p}(S^2,u^*NX)$. 
    With respect to the fiberwise identification of $\mathcal E_M$ with $\mathcal E_X \oplus \mathcal E_N$, 
    \begin{align}
        \mathfrak D_{M,i\circ u}(\eta + \nu) &= ( D^X_{u}\eta + B_u \nu + D^N_u \nu, \eta(z_1) + \nu(z_1), \eta(z_2) + \nu(z_2), \mathfrak L(\nu)),\\
        \mathfrak D_{X,u}(\eta) &= (D^X_u \eta,  \eta(z_1), \eta(z_2), 0).
    \end{align}
    Here, $\mathfrak L(\nu)$, the linearization of the operator $\mathfrak j$ at $i\circ u$, depends only on the normal variation $\nu$.
\end{proposition}

\begin{proof}
% [Proof of \autoref{prop:linearization_comparison}]
        The $\mathcal E_X$-component of $\mathfrak D_{M,i\circ u}$ is obtained from \autoref{prop:CR_splitting}. The linearization $\mathfrak L$ only depends on $\nu$ by \autoref{lem:jet_derivative}.
    \end{proof}

\subsubsection{Similarity principle lemma}
Roughly speaking, ``bootstrapping'' the transversality and orientations of $\mathfrak D_X$ to $\mathfrak D_M$ requires studying their difference, which is encoded by the a Fredholm operator acting on normal variations. 
% If $\mathbf z$ are a collection of marked points on $S^2$, and $E \to S^2$ a complex vector bundle, we denote by $W^{k-1,p}(S^2, E)_{\mathbf z}$ the subspace of $W^{k-1,p}$-sections of of $E$ which vanish on the marked points $\mathbf z$.

\begin{definition}
    Suppose that $f \colon S^2 \to M$ is a $\tilde J_X$-holomorphic map satisfying with marked points $\mathbf z := (z_1,z_2)$ such that $f(z_1) = p_1$, $f(z_2) = p_2$, and $\mathfrak j(f) = 0\in \C^{2d-1}$. Assume that $f$ factors through the hypersurface $X$, i.e. $f = i \circ u$ for a $J_X$-holomorphic map $u\colon S^2 \to X$.
    We define the operator $A_f$ by
    \begin{align*}
        A_f \colon W^{k-1,p}(\Sigma, f^*NX)&\lto W^{k-2,p}(\Sigma, f^*NX) \oplus N_{p_1}X \oplus N_{p_2}X \oplus \C^{2d-1} \\
        \nu &\longmapsto (D^N_v \nu, \nu(z_1), \nu(z_2), \mathfrak L(\nu)).
    \end{align*}
\end{definition}
The Fredholm index of the real Cauchy-Riemann operator $D^N_u$ is given by the Atiyah-Singer index theorem:
\[
\ind_{\R}(D^N_u) = 2\deg(u^* NX) + 2 = 2(2d+1).
\]
The index of $A_f$ is calculated by a standard argument, which we include for completeness. Write $\mathfrak d := D^N_u$, $\hat {\mathfrak{L}}(\nu) = (\nu(z_1),\nu(z_2),\mathfrak L(\nu))$, and set $\ell := \dim \im (\hat{\mathfrak L}|_{\ker \mathfrak d})$. By rank-nullity, $\dim \ker \mathfrak d= \dim \ker (\hat{\mathfrak L}|_{\ker \mathfrak d}) + \dim \im (\hat{\mathfrak L}|_{\ker \mathfrak d})$. Since $\ker A_f = \ker (\hat{\mathfrak L}|_{\ker \mathfrak d})$, we obtain $\dim \ker \mathfrak d = \dim \ker A_f + \ell$. By adjoining the finite-rank operator $\hat{\mathfrak L}$ to $\mathfrak d$, we obtain $A_f$, and in doing so raise $\dim \coker \mathfrak d$ by $\dim \C^{2d+1} - \ell$.  Hence
\begin{align*}
    \ind_{\C}A_f &= (\dim \ker \mathfrak d - \ell) - (\dim \coker \mathfrak d+ 2(2d+1) - \ell) \\ 
    &= \ind_{\R} \mathfrak d - 2(2d+1) = 0.
\end{align*}
To establish surjectivity of $D^N_u$ determine the orientation sign of $\ker D_u^N$, we apply the Carleman similarity principle to elements in the kernel of $A_f$. 

\begin{proposition}\label{prop:ker_A_trivial}
    The operator $A_f$ is injective, hence an isomorphism. In particular, the operator $D^N_u$ is surjective. 
    \begin{proof}
        Suppose that $\nu \in W^{k-1,p}(\Sigma, f^*NX)$ satisfies  $A_f (\nu) = 0$. In particular, $D_u^N \nu = 0$. By the Carleman similarity principle \cite[Theorem 2.3.5]{McDuff_Salamon} applied to the real Cauchy-Riemann opeator $D^N_u$, a non-zero element  $\nu \in \ker D_u^N$ has isolated zeros with positive vanishing orders summing to $\deg f^*NX = 2d$. 

        Now, $\nu(z_1) = \nu(z_2) = 0$, and the condition $\mathfrak L(\nu) = 0$ is equivalent (by \autoref{lem:jet_derivative}) to 
        \begin{align*}
            (dg_1|_{N_{p_1}X})\inv (dg_1\circ \nu)^{(r)}(z_1) &= 0, \quad \text{for }1 \le r \le d-1,\\
            (dg_2|_{N_{p_2}X})\inv (dg_2\circ \nu)^{(s)}(z_2) &= 0, \quad \text{for }1 \le s \le d.
        \end{align*}
        Hence $\nu$ vanishes to order $d$ at $z_1$, and it vanishes to order $d+1$ at $z_2$. Hence $\nu$ must be identically zero. We conclude that the Fredholm operator $A_f$ is injective; since $\ind_{\R}A_f = 0$, it is an isomorphism.
        Therefore, given $\lambda \in W^{k-2,p}(S^2, f^*NX)$, there exists a solution $\nu$ to $A_u(\nu) = (\lambda, 0)$, which implies $D^N_u(\nu) = \lambda$. Thus $D^N_u$ is surjective.
    \end{proof}
\end{proposition}

\begin{remark}
    The surjectivity of the real Cauchy-Riemann operator $D^N_u$ follows from the automatic transversality theorem of Hofer-Lizan-Sikorav \cite{HoferLizanSikorav1997}, since $u^*NX$ is a complex line bundle over $S^2$ with degree $2d>0$. However, when comparing orientations in the following section, we must identify $\ker D^N_u$ with the complex vector space $\C^{2d+1}$.
\end{remark}

\begin{remark}\label{rmk:similarity_generalization}
    The proof of \autoref{prop:ker_A_trivial} applies more generally to operators of the form 
    \[
    \nu \mapsto (\mathfrak d\nu, \nu(z_1),\nu(z_2), \mathfrak L(\nu)),
    \]
    where $\mathfrak d$ is any real Cauchy-Riemann operator. In particular, it applies at each time $t$ along a homotopy $\mathfrak d_t$ of real Cauchy-Riemann operators.
\end{remark}

Now we can establish simultaneous transversality for the moduli spaces $\M_X(J_X)$ and $\M^{d,d+1}_M(\tilde J_X)$. 
Recall that $\M_X(J_X)$ consists of simple maps passing through $p_1,p_2 \in X$. In particular, these maps pass through the open set $V:= X \setminus \ov{D_1\cup D_2}$.
By a standard transversality result \cite[\S4.4]{Wendl2015}, we can fix a generic almost complex structure $J_X \in \mathcal J_0(X)$ integrable near $p_1,p_2 \in X$ and generic on $V$, such that $\mathfrak D_X$ is surjective and $\M_X(J_X)$ is transversely cut out. 
Now, fix an arbitrary almost complex structure $\tilde J_X \in \mathcal J_D$ on $M$ which restricts to $J_X$ on the hypersurface $X\subset M$. For the section $\mathfrak s_M$ defined using $\tilde J_X$, we now claim:

\begin{corollary}\label{cor:tilde_JX_regular}
    The linearization $\mathfrak D_{M,f}$ of the section $\mathfrak s_M$ is surjective at each $f \in \mathfrak s_M\inv(0)$. Hence, the moduli space $\M^{d,d+1}_M(\tilde J_X)$ is transversely cut out.
    
    % The real Cauchy-Riemann operator $D^M_u \colon T_u \mathcal B_M \to (\mathcal E_M)_u$ is surjective, and hence the moduli space $\M_{M,1}(\mathcal T^{d-1}p, \mathcal T^d q)$ is transversely cut out for our choice of $J \in \mathcal J_{\rm flat}(M)$.
    \begin{proof}
        The linearization $\mathfrak D_{X,u}$ of $\mathfrak s_X$ is surjective at each $u \in \mathfrak s_X\inv(0)$. According to \autoref{prop:linearization_comparison}, the Fredholm operators $\mathfrak D_{M,i\circ u}$ and $\mathfrak D_{X,u}$ differ by the Fredholm operator
        \[
        \nu \longmapsto A_{i\circ u} (\nu) + B_u(\nu).
        \]
        By \autoref{prop:ker_A_trivial}, the Fredholm operator $A_f$ is surjective, and hence the above operator is surjective. In total , $\mathfrak D_{M,i\circ u}$ is surjective for all $u \in \mathfrak s_X\inv(0)$. Any $\tilde J_X$-holomorphic map $f \colon S^2 \to M$ in $\mathfrak s_M\inv(0)$ is contained in $X$ by \autoref{lem:containment}, and in particular $f = i \circ u$ for some $u \in \mathfrak s_X\inv(0)$. Hence the section $\mathfrak s_M$ is transversely cut out, which completes the proof.
    \end{proof}
\end{corollary}
% The almost complex structure $J_X \in \mathcal J_{\rm flat}(X)$ was chosen so that $D^X_u\colon T_u \mathcal B_X \to (\mathcal E_X)_u$ is surjective for any $u \in \mathcal S_X\inv(0) = \mathcal S_M\inv(0)$. By \autoref{prop:ker_A_trivial} above, the operator $A_u\colon W^{k-1,p}(\Sigma, u^*NX) \to W^{k-1,p}(\Sigma, u^*NX) \oplus \C^{2d+1}$ is, in particular, surjective. Now, it follows from \autoref{prop:linearization_difference} that the linearization
% \[
% \mathcal D^M_u := d\mathcal S_M|_u = (\mathcal D^X_u + B) \oplus  A_u
% \]
% is also surjective. Hence $\M_{M,1}(\mathcal T^{d-1}p, \mathcal T^d q)$ is transversely cut out.

\subsection{Orientations in \texorpdfstring{$X$}{X} versus \texorpdfstring{$\CP^N$}{CPN}}\label{subsec:orientations}

To recap, \autoref{cor:tilde_JX_regular} establishes transversality for the moduli spaces $\M_X(J_X)$ and $\M^{d,d+1}_M(\tilde J_X)$, which are thus manifolds of the same (complex) dimension $k+1$, where $k:= N + 2 -2d$ (cf. \autoref{ex:vdim_in_X} and \autoref{ex:vdim_2_tangencies_CPN}, respectively). 

The canonical orientation at a point $u \in \mathfrak s_X\inv(0)$ (resp $f = i \circ u \in \mathfrak s_M\inv(0)$) is furnished by the \emph{determinant} of the Fredholm linearization $\mathfrak D_{X,u}$ (resp. $\mathfrak D_{M,f} = \mathfrak D_{M,i\circ u}$). We refer the reader to \cite[\S A.2]{McDuff_Salamon} and \cite{Zinger_determinant} for background on this topic, which we briefly summarize below.

\subsubsection{Determinants}
Let $F \colon A \to B$ be a Fredholm operator between Banach spaces $A$ and $B$. The \emph{determinant} of $F$ is defined as the real vector space $\det(F) := \Lambda^{\rm max}(\ker F) \otimes_{\R} \Lambda^{\rm max}(\ker F^*)$. (By convention, $\Lambda^0V:= \R$ for a finite-dimensional real vector space $V$.)
Over the space of Fredholm operators ${\rm Fred}(A,B)$, there exists a real line bundle $\det(A,B)$ whose fiber over $F \in {\rm Fred}(A,B)$ is given by $\det(F)$.
When $F$ is complex linear, $\det(F)$ has a canonical orientation. 

Suppose that $\mathfrak d$ is a real Cauchy-Riemann operator acting on sections of a complex vector bundle $E \to \Sigma$, where $\Sigma$ is a closed Riemann surface. Then $\mathfrak d$ admits a canonical decomposition $\mathfrak d^{\rm c} + R$, where $\mathfrak d^{\rm c}$ is a first order, complex linear differential operator, and $R$ is zeroth order compact operator (since $\Sigma$ is closed) which is generally $\R$-linear; see \cite[(3.1.7)]{McDuff_Salamon} or \cite[\S2.2]{Zinger_comparison}, for example. Let $\{\mathfrak d_t\}_{t \in [0,1]}$ be the straight line homotopy from $\mathfrak d_0 = \mathfrak d^{\rm c}$ to $\mathfrak d_1 = \mathfrak d$, viewed as a map from the interval $[0,1]$ to the space of Fredholm operators. Pulling back the determinant line bundle to $[0,1]$, the canonical orientation of $\det(\mathfrak d_1)$ is transported along the bundle trivialization to an orientation of $\det(\mathfrak d_0)$. 

\begin{proposition}\label{prop:consistent_orientation}
    Suppose that $u\in \mathfrak s_X\inv(0)$, and $f := i \circ u$ is the corresponding map in $\mathfrak s_M\inv(0)$. Then the orientation on $\det(\mathfrak D_{X,u})$ coincides with the orientation on $\det(\mathfrak D_{M,f}) = \det (\mathfrak D_{M,i\circ u})$.
\end{proposition}

To make the proof more self-contained, and avoid directly invoking the determinant line bundle construction mentioned above, we first show:

\begin{lemma}\label{lem:kernel_bundle}
    For $t \in [0,1]$, let $D_t\colon A \to B$ be a continuous family of surjective Fredholm operators. Then 
    \[
    \bigsqcup_{t \in [0,1]} \ker(D_t) \lto [0,1]
    \]
    is a topological vector bundle over $[0,1]$. In particular, an orientation on $\ker (D_0)$ extends uniquely to all fibers $\ker(D_t)$.
    \begin{proof}
        For $t_0 \in [0,1]$, let $V$ be a closed complement for $\ker (D_{t_0})$: $A = \ker(D_{t_0}) \oplus V$. Since $D_{t_0}|_V$ is an isomorphism, $D_t|_V$ are isomorphisms for $t$ near $t_0$. To define a local trivialization for the vector bundle at $t_0$, we can use the continuous family of linear isomorphisms
        \begin{align*}
            \ker (D_{t_0}) &\lto \ker(D_t) \\
            \xi &\longmapsto \xi - (D_t|_V)\inv D_t \xi,
        \end{align*}
        defined for $t$ near $t_0$.
    \end{proof}
\end{lemma}

% Now consider the path of Fredholm operators parametrized by $s \in [0,1]$:
        % \[
        % \mathfrak D_s:= 
        %  \begin{pmatrix}
        %     \mathfrak D_{X,u}  & s\tilde B_u \\ 0 & A_{f}
        % \end{pmatrix}.
        % \]
         % So each $\mathfrak D_s$ is surjective. Furthermore, 
                 % Hence, it suffices to identify the orientation on 
        % \[
        % \det \begin{pmatrix}
        %                 \mathcal D^X_{u} & 0 \\ 0 & A_{u}
        %             \end{pmatrix} \cong \det(\mathcal D^X_u) \otimes \det(A_u).
        % \]
        % Now we use the homotopies $D^X_{u,t}$ and $A_{u,t}$ to compare this determinant's orientation with 
        % \[
        % \det(\mathcal D^X_{u,0}) \otimes \det(A_{u,0}).
        % \]
        % For each $t$, \autoref{prop:ker_A_trivial} applies to the operator $A_{u,t}$ (cf. \autoref{rmk:similarity_generalization}). Therefore, the orientation sign of $\det(A_{u,t})$ is $+1$ for all $t$, so the orientation sign on the tensor product $\det(\mathcal D^X_u) \otimes \det(A_u)$ agrees with that of $\det(\mathcal D^X_{u})$. Hence the orientation on $\det(\mathcal D^M_u)$ coincides with that of $\det (\mathcal D^X_u)$, which completes the proof.

The idea behind comparing the orientations on $\det(\mathfrak D_M)$ and $\det(\mathfrak D_X)$ is that the  homotopy of $D^M_{i\circ u}$ induces a homotopy for the operators $D^X_u$ and $A_{i\circ u}$, appearing in \autoref{prop:linearization_comparison}. Then \autoref{prop:ker_A_trivial} applies to all members $A_{t,i\circ u}$ of the latter homotopy, implying that the ``normal block'' $A_{i\circ u}$ has a positive orientation. The precise argument goes as follows.

\begin{proof}[Proof of \autoref{prop:consistent_orientation}]
        Thanks to \autoref{prop:linearization_comparison}, the operators $\mathfrak D_{X,u}$ and $\mathfrak D_{M,i\circ u}$ are related as follows: viewing $\xi = \eta + \nu \in W^{k-1,p}(S^2, f^*TM)$ as a column vector, 
    \begin{equation}\label{eq:linearization_block_matrix}
            \mathfrak D_{M,f}  = \begin{pmatrix}
            \mathfrak D_{X,u} & \tilde B_u \\ 0 & A_{f}
        \end{pmatrix}.
        \end{equation}
        Recall that $\mathfrak D_{X,u}$ is surjective and $A_f := A_{i\circ u}$ is an isomorphism by \autoref{prop:ker_A_trivial}.
        Consequently, $\ker (\mathfrak D_{M,f})$ is identified with $= \ker (\mathfrak D_{X,u}) \oplus \{0\}$ via the map $\iota \colon \eta \mapsto (\eta,0)$. Thus, $\iota$ induces a canonical isomorphism
        \begin{align*}
            \det(\mathfrak D_{M,f}) &= \Lambda^{\rm max} (\ker \mathfrak D_{M,f}) \\
            &\cong \Lambda^{\rm max}(\ker \mathfrak D_{X,u}) \\
            &= \det(\mathfrak D_{X,u}).
        \end{align*}
        We claim that this isomorphism preserves the canonical orientations on $\det(\mathfrak D_{M,f})$ and $\det(\mathfrak D_{X,u})$, i.e. the orientations determined by the complex-linear part of the respective Cauchy-Riemann operators. 

        For $t \in [0,1]$, let $D^X_{u,t}$ (resp. $D^N_{u,t}$) denote straight-line homotopies from $D^X_{u,0} = D^X_u$ (resp. $D^N_{u,0} = D^N_u$) to the complex-linear part $D^X_{u,1} = (D^X_u)^{\rm c}$ (resp. $D^N_{u,1} = (D^N_u)^{\rm c}$). Similarly, we define the homotopy 
        \[
        A_{u,t} (\nu) := (D^N_{u,t}(\nu), \nu(z_1),\nu(z_2), \mathfrak L(\nu)).
        \]
        Now, we can define $\mathfrak D_{X,u,t}(\eta) := (D^X_{u,t}\eta, \eta(z_1),\eta(z_2),0)$, and set
        \[
        \mathfrak D_{M,f,t} := \begin{pmatrix}
            \mathfrak D_{X,u,t} & \tilde B_u \\ 0 & A_{f,t}
        \end{pmatrix}.
        \]
        In the rest of the argument, we will drop the subscripts $f$ and $u$ from the notation.

        Choose a finite-dimensional complex vector space $V$ such that 
        \[
        \im \mathfrak D_{M,t} + V = \codom (\mathfrak D_{X}).
        \]
        We define the stabilized operators 
        \begin{align*}
            \mathfrak D^V_{X,t} (\eta,v)& := \mathfrak D_{X,t}\eta + v,\\
            \mathfrak D^V_{M,t} (\eta,v)& := \begin{pmatrix}
                D_{X,t}\eta + t \tilde B+ v \\ 
                A_t \nu
            \end{pmatrix}.
        \end{align*}
        Since $A_t$ is an isomorphism for all $t$ (cf. \autoref{rmk:similarity_generalization}), the stabilized operators have isomorphic kernels:
        \[
        \Phi_t\colon \ker \mathfrak D^V_{X,t} \cong \ker \mathfrak D^V_{M,t} : \quad (\eta,v) \mapsto (\eta,0,v).
        \]
        This isomorphism intertwines projection to $V$, and $\Phi_0$ is complex linear. After stabilization, the operators $\mathfrak D^V_{X,t}$ and $\mathfrak D^V_{M,t}$ are surjective for all $t$. Hence, by \autoref{lem:kernel_bundle}, their kernels form vector bundles over $[0,1]$, with fibers oriented-isomorphic via $\Phi_t$ for all $t \in [0,1]$. In particular, at $t=1$ we can form the short exact sequence
        % https://q.uiver.app/#q=WzAsMTAsWzAsMCwiMCJdLFsxLDAsIlxca2VyIFxcbWF0aGZyYWsgRF9YIl0sWzIsMCwiXFxrZXIgXFxtYXRoZnJhayBEXlZfe1gsMX0iXSxbMywwLCJWIl0sWzQsMCwiMCJdLFsxLDEsIlxca2VyIFxcbWF0aGZyYWsgRF9NIl0sWzAsMSwiMCJdLFsyLDEsIlxca2VyIFxcbWF0aGZyYWsgRF5WX3tNLDF9Il0sWzMsMSwiViJdLFs0LDEsIjAiXSxbMCwxXSxbMSwyXSxbMiwzXSxbMyw0XSxbMSw1LCJcXG9wbHVzIFxcezBcXH0iXSxbNiw1XSxbNSw3XSxbNyw4XSxbOCw5XSxbMyw4LCJcXGlkX1YiXSxbMiw3LCJcXFBoaV8xIl1d
        \[\begin{tikzcd}
        	0 & {\ker \mathfrak D_X} & {\ker \mathfrak D^V_{X,1}} & V & 0 \\
        	0 & {\ker \mathfrak D_M} & {\ker \mathfrak D^V_{M,1}} & V & 0
        	\arrow[from=1-1, to=1-2]
        	\arrow[from=1-2, to=1-3]
        	\arrow["\iota", from=1-2, to=2-2]
        	\arrow[from=1-3, to=1-4]
        	\arrow["{\Phi_1}", from=1-3, to=2-3]
        	\arrow[from=1-4, to=1-5]
        	\arrow["{\id_V}", from=1-4, to=2-4]
        	\arrow[from=2-1, to=2-2]
        	\arrow[from=2-2, to=2-3]
        	\arrow[from=2-3, to=2-4]
        	\arrow[from=2-4, to=2-5]
        \end{tikzcd}\]
        Since the maps $\Phi_1$ and $\id_V$ preserve orientation, it follows that $\iota$ does as well. This completes the proof.
    \end{proof}

In summary, we have shown:
\begin{corollary}
    The map $i_\# \colon \M_X(J_X) \lto \M^{d,d+1}_M(\tilde J_X)$
    is an orientation-preserving diffeomorphism between smooth, oriented manifolds of complex dimension $k+1$, where $k:=N+2-2d$.
\end{corollary}

\subsection{Flattening the almost complex structures: compactness}
As demonstrated by \autoref{ex:choice_of_J}, the fact that the almost complex structure $\tilde J_X \in \mathcal J_D$ is regular is insufficient to conclude that $\tilde J_X \in \mathcal J_D^{\rm CM}$. In other words, the intersection of $\ev(\M^{d,d+1}_M(\tilde J_X))$ with generic cycles in $M$ of codimension $k+1$ does not \emph{a priori} compute the McDuff-Siegel invariant.

In this section, we argue that $\tilde J_X$ does, in fact, compute the McDuff-Siegel invariant. The strategy is to degenerate (or ``flatten'') a sequence of almost complex structures $J_\nu \to \tilde J_X$, where $J_\nu \in \mathcal J^{\rm CM}_D$ are McDuff-Siegel regular, and prove a compactness result for $J_\nu$-holomorphic conics in $M$ converging to a $\tilde J_X$-holomorphic limit.

\begin{definition}
    Let $\ev_X \colon \M_X(J_X) \to X$ and $\ev_M \colon \M^{d,d+1}_M(\tilde J_X) \to M$ denote the evaluation maps. For $\Lambda$ a generic codimension $k+1$ hyperplane in $M = \CP^N$, we define constrained moduli spaces
    \begin{align*}
        \M_X(J_X;\Lambda) &:= \ev_X\inv(\Lambda \cap X),\\
        \M^{d,d+1}_M(\tilde J_X;\Lambda) &:= \ev_M\inv(\Lambda).
    \end{align*}
\end{definition}
These constrained moduli spaces are smooth, compact, 0-dimensional manifolds. 

% Let $\ev\colon \Mbar_{M,2L}(\mathcal T^{d-1}p_1, \mathcal T^{d}p_2) \to M$ denote the evaluation map. Then the image of 
% \[
% \Mbar_{M,2L}(\mathcal T^{d-1}p_1, \mathcal T^{d}p_2)\setminus \M_{M,2L}(\mathcal T^{d-1}p_1, \mathcal T^{d}p_2)
% \]
% under $\ev$ is contained in the hypersurface $X$, and is covered by the images of smooth maps (to $X$!) from manifolds of dimension at most $\dim_{\R} \M_{M,2L}(\mathcal T^{d-1}p_1, \mathcal T^{d}p_2) - 2$. Hence, $\ev$ defines a pseudocycle in $X$.

\begin{proposition}\label{prop:compactness_2pt_hypersurface}
    Suppose that $(J_\nu)$ is a sequence of almost complex structures in $\mathcal J^{\rm CM}_D$ such that $J_\nu \to \tilde J_X$ in the $C^\infty$ topology. Suppose that $\Lambda$ is a general codimension $k+1$ hyperplane in $M = \CP^N$, and that $u_\nu\colon C_\nu \to M$ are $J_\nu$-holomorphic maps in the constrained moduli space $\M^{d,d+1}_{M}(J_\nu; \Lambda)$. Then the sequence $(u_\nu)$ converges in the Gromov topology to a simple map $u$ in the constrained moduli space $\M^{d,d+1}_{M}(\tilde J_X; \Lambda) \cong \M_X(J_X; \Lambda)$. 
    \begin{proof}
    First, we note that the Gromov limit $u\colon C \to M$ of the sequence $(u_\nu)$ satisfies the tangency constraints at $p_1$ and $p_2$. Indeed, since $J_\nu \to J$, for $\nu$ sufficiently large, each $J_\nu$ is integrable on a small neighborhoods in $U_1,U_2 \subset M$ containing $p_1,p_2$. By the definition of Gromov convergence, the domain $C$ is a nodal Riemann surface of arithmetic genus 0 containing marked points $z_1,z_2 \in C\setminus {\rm nodes}$, and for $i = 1,2$, there exists a sequence of M\"obius transformations $\phi_\nu \in \Aut(C_\nu)$ such that the holomorphic functions 
    \[
    h_{i,\nu} := g_i \circ u_\nu \circ \phi_\nu \colon C_\nu \lto \C
    \]
    converge uniformly on compact subsets of $C_\nu \cong \CP^1$ to $\tilde h_i :=g_i \circ u$ as $\nu \to \infty$. Furthermore, the marked points $z_{1,\nu}, z_{2,\nu} \in C_\nu$ satisfy $z_i = \lim_{\nu \to \infty} \phi_\nu\inv (z_{i,\nu})$. 
    Hence, working in holomorphic coordinates on $C_\nu$ centered at $z_{1,\nu}$ (resp. $z_{2,\nu}$), the jet constraint condition on $(u_\nu)$ implies that the Taylor coefficients of $h_{1,\nu}$ (resp. $h_{2,\nu}$) of order $\le d-1$ (resp. order $\le d$) vanish for all $\nu$. Hence, by Gromov convergence, the same is true of $h_1,h_2$ at the marked points $z_1,z_2$, respectively. Therefore $u\colon C \to M$ satisfies the jet constraints at $p_1,p_2$ as well.
    
    It remains to prove that $u$ is a simple map for a general hyperplane $\Lambda$. 
    We divide the proof into three cases, depending on the dual graph type of $u$, and rule out Cases 2 and 3 where $u$ is not a simple map.
    \begin{enumerate}[\emph{Case} 1:]
            \item $C \cong \CP^1$. 
            In this case, a $J$-holomorphic curve $C \to X$ in the class $2L$ is contained in $X$ by \autoref{lem:containment}. Hence $u$ is by definition an element of $\M^{d,d+1}_{M}(\tilde J_X; \Lambda) \cong \M_X(J_X; \Lambda)$.
            
            \item \emph{$C$ has at least one node, and no ghost components.} Since $h(\beta) = 2$, the normalization of $C$ has two smooth components $C_1,C_2$ of arithmetic genus 0. Write $u_i := u|_{C_i}$ for the restrictions. Both classes $u_*[C_i]$ have $\omega$-area 1. We now consider two sub-cases:
            \begin{enumerate}[{(a)}]
                \item \emph{$z_1,z_2$ lie in the same component, say $C_1$}. Let $u_1 := u|_{C_1}$. By \autoref{lem:containment}, the contact orders at $z_1,z_2$ force $\im u_1 \subset X$. However, $\deg u_1 = 1$, and $J_X$ is chosen generically on $X$. Thus, $u_1$ is an element of the (regular) moduli space of simple $J_X$-holomorphic maps to $X$ passing through $p_1$ and $p_2$, in some class $\beta_1$ with $h(\beta_1) = 1$. This moduli space has expected dimension 
                \[
                2(\dim_{\C}X - 3) + 2\langle c_1(TX),\beta\rangle + 2(1-\dim_{\C} X) = 2-2d.
                \]
                Since $d \ge 2$ and this moduli space is regular, this moduli space is empty. Therefore, such a map $u$  cannot exist.
                
                \item \emph{$z_1 \in C_1$ and $z_2 \in C_2$:}
                The component $C_1$ is forced into $X$ because the contact order at $p_1$ is $d+1$, while $[u_1] \cdot X = d$ (as in \autoref{lem:containment}). We claim that $\im u_2 \subset X$ as well. Indeed, the node of $C_2$ meets $\im u_1 \subset X$ along with $z_2$. Then the intersection number of $u_2$ is at least $d+1>d$, so by intersection positivity we also have $\im u_2 \subset X$ as well.
                In total, $\im u \subset X$. 
                If $u(C_1) \ne u(C_2)$, the map $u$ lies in a regular moduli space of maps with expected dimension $2k= \dim_{\R} \M_X(J_X) - 2$. A general codimension $k+1$ hyperplane $\Lambda$ avoids these maps in $M$.
                If the images coincide, there is an underlying simple map $v\colon \CP^1 \to X$ with $\im v = \im u$, whose domain marked points pass through $p_1$ and $p_2$.
                By the dimension calculation in Case 2(a) above, $v$ lies in a moduli space of dimension $2k$. Again, $\Lambda$ avoids the locus of such maps in $M$. 
            \end{enumerate}

            \item \emph{$C$ has at least one ghost component $C_{\rm gh}\subset C$.} By stability, $C_{\rm gh}$ contains at least three special points (marked points plus nodes). There are three sub-cases to consider:
            \begin{enumerate}
                \item \emph{$C_{\rm gh}$ contains two marked points $z_1, z_2$:} This case is impossible since the points map to $p_1 \ne p_2$ in $X$, while $u$ is constant on $C_{\rm gh}$.
                \item \emph{$C_{\rm gh}$ contains the marked point $z_1$:} Since $h(\beta) = 2$, there are at most two effective domain components of $C$. By stability, and the discussion in the above Case 3(a), the only remaining configuration is for $C_{\rm gh}$ to share a node with two effective components $C_1,C_2$ of degree 1. One of these components, say $C_1$, contains the second marked point $z_2$ mapping to $p_2 \in X$. Since $u(C_{\rm gh}) = p_1$, the image of $u_1:= u|_{C_1}$ contains both $p_1$ and $p_2$. Since $u_1$ has degree 1 it is simple. By the discussion in Case 2(a), $u_1$ belongs to a moduli space of expected dimension less than $2k$. Hence, the hyperplane $\Lambda$ avoids such maps. 
                \item \emph{$C_{\rm gh}$ contains the marked point $z_2$:}
                The analysis is the same as Case 3(b), so $\Lambda$ generically avoids the locus of such maps.
            \end{enumerate}
        \end{enumerate}
    The three cases exhaust the possible dual graph types of the $J$-holomorphic map $u\colon C \to M$. Cases 2 and 3 were shown to avoid a generic codimension $k+1$ hyperplane $\Lambda \subset M$. Therefore $u$ must be a simple $J$-holomorphic map in Case 1. Hence $u$ defines an element of the constrained moduli space
    \[
    \M^{d,d+1}_{M}(\tilde J_X; \Lambda) \cong \M_X(J_X; \Lambda).\qedhere
    \]
    \end{proof}
\end{proposition}

The above compactness result, combined with regularity of $\tilde J_X$, allows us to compute the McDuff-Siegel invariant using the moduli space $\M^{d,d+1}_M(\tilde J_X)$, by an implicit function theorem argument:

\begin{corollary}\label{cor:MS_invariant_using_J}
    For a generic codimension $k+1$ hyperplane $\Lambda \subset M$, 
    \[
    \GW_{M,2L}^{(d,d+1)}( H^{k+1})= \#_{\Z} \M^{d,d+1}_M(\tilde J_X;\Lambda),
    \]
    where $\#_{\Z}$ denotes the signed count of points in a compact, oriented 0-dimensional manifold. 
    \begin{proof}
        We consider the universal moduli space
        \[
        \pi\colon  \M^{\mathcal J_D, s}_{M,A}(\mathcal T^{d-1} p_1, \mathcal T^{d}p_2, \Lambda) \lto \mathcal J_D.
        \]
        By definition, it is the zero locus of the section 
        \[
        \mathfrak s_M^{\rm univ}\colon \mathcal B_M \times \mathcal J_D \lto \mathcal E_M \times M^{\times 3} \times F: \quad  (f,J) \longmapsto (\overline{\partial}_J f, \ev_{M,1}(f), \ev_{M,2}(f), \mathfrak j(f)).
        \]
        At $J = \tilde J_X$, the section $\mathfrak s^{\rm univ}_M(f,\tilde J_X) \equiv \mathfrak s_M$. 
        Before imposing the $\Lambda$ constraint, the $\mathcal B_M$-linearization of $\mathfrak s^{\rm univ}_M(f,\tilde J_X)$, holding $\tilde J_X$ fixed, is nothing but the surjective Fredholm operator $\mathfrak D_M$. Hence, after imposing the $\Lambda$ constraint, for each $u \in \M_X(\tilde J_X;\Lambda)$, the $\mathcal B_M$-linearization of the constrained moduli problem is a surjective, index zero Fredholm operator denoted $D^{\rm univ}_u$. 

        Hence $D^{\rm univ}_u$ is an isomorphism at each $u \in \M_X(J_X;\Lambda)$.  By the parametrized\footnote{The parameter is the almost complex structure $J \in \mathcal J_D$.} implicit function theorem (see \cite[Theorem 4.3.8]{Wendl2015}, for example), for each $x$ there exist neighborhoods $u \in V_u\subset \mathcal B^{k,p}$ and $W_u \subset \mathcal J_D$, such that for all $J \in W_u$, there is a unique transversely cut out element of $u' \in ( \mathfrak{s}^{\rm univ}_M)\inv(0) \cap V_{u}$. Furthermore, the orientation of $u'$ coincides with that of $u$. 
        Since $\M^{d,d+1}_M(\tilde J_X;\Lambda)$ is compact and 0-dimensional, it contains finitely many elements $u^1,\dots,u^m$. We denote the corresponding implicit function theorem neighborhoods in $\mathcal J_D$ by $W_i := W_{u^i}$, and in $\mathcal B_M$ by $V_i := V_{u^i}$, where $i=1,\dots,m$.

        Choose a sequence $(J_\nu)$ of almost complex structures $J_\nu \in \mathcal J^{\rm CM}_D$ such that $J_\nu \to J$ in the $C^\infty$ topology. Then, when $\nu$ is sufficiently large, $J_\nu$ belongs to all the $W_i$. Hence, by the previous paragraph, there is a unique $J_\nu$-holomorphic curve $u_\nu^i$ contained in $\M^{d,d+1}_M(J_\nu;\Lambda) \cap V_i \subset ( \mathfrak{s}^{\rm univ}_M)\inv(0) \cap V_{i}$.
        On the other hand, when $\nu$ is sufficiently large, $\M^{d,d+1}_M(J_\nu;\Lambda)$ is contained in $\cup_i V_i$ by \autoref{prop:compactness_2pt_hypersurface}. Therefore, if we fix an almost complex structure $J_{\rm fix} = J_\nu$ for $\nu \gg 0$, the moduli spaces $\M^{d,d+1}_M(J_{\rm fix};\Lambda)$ and $\M^{d,d+1}_M(\tilde J_X;\Lambda)$ coincide as compact, oriented 0-dimensional manifolds. 
        Now, since $J_{\rm fix} \in \mathcal J_D^{\rm CM}$, this almost complex structure defines the McDuff-Siegel invariant:
        \[
        \GW^{(d,d+1)}_{M,2L}(H^{k+1}) = \#_{\Z} \M^{d,d+1}_M(J_{\rm fix};\Lambda) = \#_{\Z} \M^{d,d+1}_M(\tilde J_X;\Lambda).
        \]
        This completes the proof. 
    \end{proof}
\end{corollary}

Finally, we can deduce comparison between the 2-point GW invariant of $X$ and the McDuff-Siegel invariant of conics in $M = \CP^N$ with tangency constraints $(d,d+1)$.

\begin{corollary}\label{cor:tangency_equals_GW_of_X}
    Let  $X\subset M$ be a degree $d$ symplectic hypersurface satisfying $k:= N+2-2d \ge 0$. Let $h \in H^2(X;\Z)$ denote the restriction of the hyperplane class to $X$. Then
    \[
    \sum_{i_*B = 2L} \langle \pt, \pt, h^{k+1} \rangle_{B,0,3}^X = \GW_{M,2L}^{(d,d+1)}( H^{k+1}).
    \]
    \begin{proof}
        Let $J_X \in \mathcal J_0(X)$ be the $\omega$-compatible almost complex structure on $X$ chosen in \S\ref{subsec:transversality}, and let $\tilde J_X\in \mathcal J_D$ denote its extension to $M = \CP^N$. According to \autoref{prop:McDuff-Siegel_main_result}, the almost complex structure $J_X$ is regular for the ordinary 2-point GW invariant in $X$ given by
        \begin{equation}\label{eq:GW_sum_MX}
            \sum_{i_*B = 2L} \langle \pt, \pt, h^{k+1} \rangle_{B,0,3}^X = \sum_{i_*B = 2L}\GW^{(0,0)}_{X,B}(h^{k+1}) = \#_{\Z} \M_X(J_X;\Lambda),
        \end{equation}
        where $\Lambda\subset M$ is a generic codimension $k+1$ hyperplane, whose intersection with $X$ is Poincar\'e dual to the insertion $h^{k+1}$. By the discussion in \S\S\ref{subsec:transversality}--\ref{subsec:orientations}, the moduli spaces $\M^{d,d+1}_M(\tilde J_X;\Lambda)$ and $\M_X(J_X;\Lambda)$ coincide as compact, oriented, 0-dimensional manifolds. In particular,
        \[
         \#_{\Z} \#_{\Z} \M_X(J_X;\Lambda)  \#_{\Z} \M^{d,d+1}_M(\tilde J_X;\Lambda).
        \]
        \autoref{cor:MS_invariant_using_J} implies that 
        \[
        \#_{\Z} \M^{d,d+1}_M(\tilde J_X;\Lambda) = \GW^{(d,d+1)}(H^{k+1})
        \]
        So, by \eqref{eq:GW_sum_MX}, 
        \[
        \sum_{i_*B = 2L} \langle \pt, \pt, h^{k+1} \rangle_{B,0,3}^X =\GW^{(d,d+1)}_M(H^{k+1}). \qedhere
        \]
    \end{proof}
\end{corollary}

\subsection{Counting conics with local tangency constraints}
It remains to compute the McDuff-Siegel invariant $\GW^{(d,d+1)}_M(H^{k+1})$ in $M = \CP^N$. 
Our calculation is inspired by the 1-point tangency invariant in $\CP^N$ computed in \cite[Prop. 3.4]{CM_lagrangian}.

\begin{proposition}\label{prop:Bezout_count}
    Let $d \ge 2$ and $k:= N+2 -2d \ge 0$. Fix distinct points $p,q \in \CP^N$ and generic local holomorphic divisors $D_p, D_q$. Let $\Lambda \subset \CP^N$ be a general linear subspace of codimension $k+1$. 
    Then:
    \begin{enumerate}
        \item There are $d!(d-1)!$ pairs $(C,r)$ where $C$ is a smooth conic though $p$ and $q$ with contact multiplicity $d,d+1$ with $D_p, D_q$, and $r \in C \cap \Lambda$. The number of distinct conics is
        \[
        \begin{cases}
            \tfrac{1}{2} d!(d-1)! & \text{ if }k=0,\\ 
            d!(d-1)! & \text{ if }k \ge 1.
        \end{cases}
        \]
        \item The McDuff-Siegel invariant counting $d$-balanced conics intersecting $\Lambda$ is given by
        \[
        \GW^{(d,d+1)}_{\CP^N,2L}(H^{k+1}) = d!(d-1)!.
        \]
    \end{enumerate}
\end{proposition}

\begin{remark}
    \autoref{prop:Bezout_count} has several precedents in the literature. 
    \begin{enumerate}
        \item If $X_d \subset \CP^N$ denotes a degree $d$ hypersurface, Bonavero-H\"oring \cite{BonaveroHoring} obtain prove a count of conics in $X_d$. In particular, \cite[Theorem 1.1]{BonaveroHoring} applies when $k=0$ and proves the count of $\tfrac{1}{2} d!(d-1)!$ distinct conics in $X_d$ through distinct points $p,q \in X_d$. Their proof, see \cite[\S2.2]{BonaveroHoring}, also uses the spanning plane associated to a conic.

        \item For $k \ge 0$ and $d \ge 3$, Beauville \cite[Proposition 3]{Beauville} proves
        \[
        \langle H^{k+1}, \pt, \pt \rangle^{X_d}_{0,2L,3} = d!(d-1)!
        \]
        using quantum cohomology.
        
        \item Pan \cite{Pan2018} studies conics on low-degree complete intersections. For a hypersurface $X_d$, consider the fiber $\mathcal F = (\ev_1,\ev_2)\inv(p,q) \subset \Mbar_{0,2}(X_d,2)$. When the divisor germs $D_p,D_q$ in the upcoming proof come from $X_d$, \autoref{lem:containment} forces conics in our argument into $X_d$. Actually, our compactification $\sM^{d,d+1}$ coincides with Pan's fiber $\mathcal F$. However, our proof applies in the cases $k=0,1$ not considered by Pan.
    \end{enumerate}
\end{remark}

\subsubsection{Setup}
First choose homogeneous coordinates $[X,Y,Z]$ on $\CP^N$, where $X$ and $Y$ are complex numbers and $Z = (Z_1,\dots,Z_{N-1}) \in \C^{N-1}$, such that 
\[
p = [1,0,0] \qand q = [0,1,0].
\]
Passing to an affine coordinate chart $(Y/X,Z/X) =: ( y,  z)$ centered at $p$, we can choose the local holomorphic divisor $D_p$ to be the graph of a polynomial map
\[
\Phi_p ( z) = \sum_{j=2}^d \phi_{j,p}( z) + O(| z|^{d+1}),
\]
where $\phi_{j,p}$ is homogeneous of degree $j$.
Namely, $D_p$ is the zero locus of the polynomial $ y - \Phi_p ( z)$ (with $(y,z)$ contained in a small neighborhood of $0$). Likewise, in affine coordinates $(x,z):= (X/Y, Z/Y)$ near $q$, we can prescribe $D_q$ to be the graph of
\[
\Phi_q(z) = \sum_{j=2}^{d+1}\phi_{j,q}(z) + O(|z|^{d+2}).
\]
We suppress the higher-order terms in $\Phi_p, \Phi_q$ since they do not affect the prescription of contact orders. 

We now consider conics in $\CP^N$ passing through $p$ and $q$. 
Generally, a smooth, irreducible conic in $\CP^N$ admits a parametrization of the form $[s,t] \mapsto [u_1s^2 + u_2t^2 + u_3st]$, where $u_1,u_2,u_3 \in \C^{N+1}$ are non-zero and linearly independent. 
For conics passing through $p$ and $q$, by reparametrizing the domain we can assume that $u\colon \CP^1 \to \CP^N$ maps $[1,0]$ to $p$ and $[0,1]$ to $q$. Then a general conic through $p$ and $q$ is parametrized by
\[
u([s,t]) = [s^2 + a st, t^2 + b st, cst],
\]
where $a,b \in \C$ and $c \in \C^{N-1}$.
Working in affine coordinates near $p$, and putting $s=1$, the equation of $D_p$ along the curve $u$ becomes
\begin{equation}\label{eq:conic_Phi_p}
    \frac{t^2 + b t}{1+a t} - \Phi_p\left( \frac{ct}{1+a t}\right) = b t + O(t^2),
\end{equation}
since $\Phi_p$ has no linear term. Now, $b \equiv 0$ since we require the contact multiplicity of $u$ at $p$ to be at least $2$. Similarly, by working in affine coordinates near $q$, we deduce $a \equiv 0$, and hence $u \equiv [s^2 ,t^2 , cst]$. Since $u$ is required to be a smooth, irreducible conic (rather than a double line), we require $c \ne 0$. With the simplifications $a,b=0$ in effect, \eqref{eq:conic_Phi_p} reads
\[
t^2 - \Phi_p(ct) = (1-\phi_{2,p}(c))t^2 - \sum_{j>2}^d \phi_{j,p}(c) t^j + O(t^{d+1}).
\]
For $d \ge 3$, the map $u$ has contact order \emph{at least} $d$ at $p$ if and only if
\begin{equation}\label{eq:p_equations}
   \phi_{2,p}(c) = 1 \qand \phi_{3,p}(c) = \cdots = \phi_{d-1,p}(c) = 0.
\end{equation}
By the same argument, $u$ has contact order \emph{at least} $d+1$ at $q$ if and only if
\begin{equation}\label{eq:q_equations}
   \phi_{2,q}(c) = 1 \qand \qand \phi_{3,q}(c) = \cdots = \phi_{d,q}(c) = 0.
\end{equation}
When $d=2$, we only require $\phi_{2,q}(c) = 1$. 

\begin{remark}\label{rmk:exact_contact_multiplicity}
For exact contact multiplicities, we additionally require
\[
\phi_{d,p}(c)\ne0,\qquad
\phi_{d+1,q}(c)\ne0
\]
in the case $d\ge 3$, and $1-\phi_{2,p}(c)\ne0$ in the $d=2$ case. 
\end{remark}

\subsubsection{The variety \texorpdfstring{$\sM$}{M}} 
Now we define a smooth projective variety $\sM^{d,d+1}$ which compactifies the moduli space of smooth, irreducible conics with contact orders at least $(d,d+1)$ at $p,q$. 
Let $Q,R \in H^0(\CP^{N-2},\mathcal O(2))$ be generic quadrics.

\begin{definition}
    When $d \ge 3$, define $\sM^{d,d+1}$ as the complete intersection in $\CP^{N-2}$ given by 
    \begin{align*}
         &R=0,  \\
         &\phi_{3,p}= \cdots = \phi_{d-1,p} =0,\\
         &\phi_{3,q} = \cdots = \phi_{d,q} =0.
    \end{align*} 
    When $d=2$, we define $\sM^{2,3} \cong \CP^{N-2}$ to be the projectivization of $\C^{N-1} \ni c$. 
    For all $d \ge 2$, define $\Delta^{d,d+1} := \sM^{d,d+1} \cap \{Q=0\}$.
\end{definition}
In what follows, we denote $\sM:= \sM^{d,d+1}$ and $\Delta := \Delta^{d,d+1}$.
By Bertini's theorem, $\sM$ and $\Delta$ are smooth projective varieties, and 
\[
    \deg \sM = \frac{d!(d-1)!}{2} .
\]

Returning to the choice of local divisors $D_p, D_q$, we take $\phi_{2,p}:= R+Q$ and $\phi_{2,q}:= Q$ in \eqref{eq:p_equations} and \eqref{eq:q_equations}, respectively. Hence, $\phi_{2,p} - \phi_{2,q} = R$. For this choice of local divisors $D_p, D_q$, we have:

\begin{lemma}
    The open subset $\{Q \ne 0\} \subset \sM$ parametrizes smooth conics in $\CP^N$ with contact orders at least $d,d+1$ at $p,q$. The locus $\Delta \subset \sM$ parametrizes double lines with this contact profile.
    \begin{proof}
        Let $[c] \in \sM$ satisfy $Q(c) \ne 0$, where $c \in \C^{N-1}$. By rescaling, the only two representatives of $[c]$ satisfying $Q=1$ are $\pm c$. The corresponding conics
        $u_{\pm c} ( [s,t]) = [s^2, t^2, \pm cst]$ differ by a reparametrization:
        \[
            u_{-c}([s,t]) = u_c([s,-t]).
        \]
        Therefore $[c] \in \{Q \ne 0\}$ corresponds to a unique smooth, irreducible conic $\im (u_c) \subset \CP^N$ with the required contact profile. 
    \end{proof}
\end{lemma}

\subsubsection{The universal curve \texorpdfstring{$\sC$}{C}} 
If $m \in \sM$, we denote the corresponding conic in $\CP^N$ by $C_m$. 
The \emph{universal conic} over $\sM$ is defined as 
\begin{equation}
\label{eq:universal_conic}
\sC:= \{ (m,r) \colon m \in \sM, r \in C_m \}.
\end{equation}
Recall that every conic $u([s,t]) = [u_1 s^2 + u_2t^2 + u_3st]$ in $\CP^N$ spans a plane: $\mathbb{P}({\rm span}\{u_1,u_2,u_3\})$. We can actually describe $\sC$ as a subvariety of a projective bundle over $\sM$ with the planes as fibers.

Let $e_1 := (1,0,0) \in \C^{N+1}$ and $e_2:= (0,1,0) \in \C^{N+1}$. For $m = [c] \in \sM$, define the plane
\[
    \Pi_m := \mathbb P(\C e_1\oplus \C e_2 \oplus \C c) = \{ [X,Y,\lambda c] \}.
\]
% Every plane containing $\ov{pq}$ arises this way for some $[v] \in \CP^{N-2}$. 
$\Pi_m$ is the fiber of the projective bundle 
\[
\sP := \mathbb P(\mathcal O_{\sM}^{\oplus 2} \oplus \mathcal O_{\sM}(-1))=\{ ([v], [X:Y:Z] ) \in \sM \times \CP^N \mid Z \in \C v \}.
\]
Projection to the $\CP^N$ factor defines the map $\ev\colon \sP \to \CP^N$.

% Recall that a conic spans a plane. Therefore we have a morphism $i\colon \sC \to \sP$ given by $(m,r) \mapsto (m,r) \in \Pi_m$, where $\Pi_m$ is the plane spanned by $C_m$. 

% In general, many conics span the same plane.
\begin{lemma}
    The universal conic $\sC$ is a smooth algebraic hypersurface in $\sP$ cut out by the quadric $XY =Q$.
    \begin{proof}
        For $m=[c] \in \sM$, we claim that the conic $C_m$ is isomorphic to
        \begin{equation}
        \label{eq:conic_fiberwise_equation}
        \{ [X,Y,\lambda c] \in \Pi_m  \mid XY = \lambda^2 Q(c)\}.
        \end{equation}
        This curve does not depend on the choice of representative $c$ of $m=[c]$.
        By substituting $u_c([s,t]) = [s^2,t^2,cst]$, we obtain
        \[
            XY = s^2 t^2 = s^2 t^2 Q(c) = Q(cst).
        \] 
        Therefore \eqref{eq:conic_fiberwise_equation} is isomorphic to $C_m$. The smoothness of $\sC$ over $\Delta$ follows from our generic choice of $Q$. 
    \end{proof}
\end{lemma}

\begin{remark}
    Note that $\dim \sC = k+1$. Furthermore, since $\Delta \subset \sM$ has dimension $k-1$,\footnote{When $k=0$, the locus $\Delta$ is empty.} the locus of reducible conics $\sC_{\Delta} := \pi\inv(\Delta)$ has dimension at most $k$. 
\end{remark}

\subsubsection{Counting intersections with \texorpdfstring{$\Lambda$}{Lambda}}
Let $\Lambda \subset \CP^{N}$ be a general codimension $k+1$ linear subspace. Since $\ev(\sC_{\Delta})$ has dimension at most $k$, the intersection of $\Lambda$ with $\ev(\sC)$ consists of pairs $(C,r)$ where $C$ is a smooth, irreducible conic with contact orders $(d,d+1)$ at $p,q$, and $r \in C \cap \Lambda$. (Compare \autoref{rmk:exact_contact_multiplicity}.) 
The intersections of $\ev(\sC)$ and $\Lambda$ are transverse, and calculated by
\[
    \ev\inv(\Lambda) = \int_{\sC} \ev^* H^{k+1},
\]
where $H$ denotes the hyperplane class in $\CP^N$. 
The integral is transferred to the projective bundle $\sP$ by viewing $\sC$ as the quadric $\{XY = Q\}\subset \sP$.
Indeed, let $\xi := c_1(\mathcal O_{\sP}(1))$; since $\ev^*H = \xi$ and $\PD_{\sP}[\sC] = 2\xi$, 
\[
    \int_{\sC} \ev^* H^{k+1} = \int_{\sC} \xi^{k+1} = 2\int_{\sP} \xi^{k+2}.
\]
The integral over $\sP$ is transferred by $\sM$ using the section 
\[
  \sS:=  \{([c], [0,0,c]) \mid [c] \in \sM\},
\]
canonically isomorphic to $\sM$, and Poincar\'e dual to $\xi^2$. The isomorphism $\sS \cong \sM$ identifies
\[
\xi \mapsto h:= c_1(\mathcal O_{\sM}(1)),
\]
whence:
\begin{align*}
    \int_{\sP}\xi^{k+2} &= \int_{\sP} \xi^2 \cup \PD_{\sP} [\sS] \\
    &= \int_{\sS} \xi^k \\ 
    &= \int_{\sM} h^k \\
    &= \deg \sM \\
    &= \tfrac{1}{2}d!(d-1)!.
\end{align*}
Consequently, 
\[
    \int_{\sC} \ev^* H^{k+1} = 2\int_{\sP} \xi^{k+2} = d!(d-1)!.
\]
Now, when $k=0$, a conic $(C,r)$ counted above meets the hyperplane $\Lambda$ twice, so there are $\tfrac{1}{2}(d-1)!d!$ distinct conics meeting $\Lambda$. When $k \ge 1$, there is a unique intersection point. 

To see why, note that $\Lambda$ avoids the linear $L=\ov{pq}$ since $\Lambda$ has codimension $k+1 \ge 2$. Suppose a conic $C_m$ meets $\Lambda$ at two points. Then the line $L'$ between these two points is contained in $\Lambda$ and in $\Pi_m$.
But $L$ belongs $\Pi_m \cong \CP^2$, so $L$ and $L'$ intersect, which contradicts $\Lambda \cap L = \varnothing$. Hence $C_m$ can only meet $\Lambda$ at one point, as asserted. So in the case $k \ge 1$,  the number of distinct conics meeting $\Lambda$ is $d!(d-1)!$.

\subsubsection{Regularity and the McDuff-Siegel invariant}
It is well-known that the standard complex structure $J_0$ on $\CP^N$ is regular \cite[\S7.4]{McDuff_Salamon}.
By degenerating a sequence of almost complex structure $J_\nu \in \mathcal J^{\rm CM}_D$ to $J_0$, our compactness criterion, \autoref{prop:compactness_2pt_hypersurface}, and implicit function theorem argument, \autoref{cor:MS_invariant_using_J}, imply that 
\[
\GW^{(d,d+1)}_{\CP^N,2L}(H^{k+1}) = \#_{\Z} \ev(\sC) \cap \Lambda.
\]
The intersection of $\ev(\sC)$ and $\Lambda$ is transverse in $\CP^N$, and all intersections contribute positively. Hence, for all $k \ge 0$, 
\[
\GW^{(d,d+1)}_{\CP^N,2L}(H^{k+1}) = d!(d-1)!.
\]
This completes the proof of \autoref{prop:Bezout_count}.

\appendix
\section{Pseudocyle GW invariants and FOP invariants on semi-positive manifolds}\label{sec:FOP_appendix}

%\subsection{Pseudocycle GW invariants for semipositive manifolds}\label{subsec:pseudocycle_GW_invariants}

\subsection{Context}
% The purpose of this note is to relate two approaches to Gromov-Witten (GW) theory on a semipositive symplectic manifold $(X,\omega)$. 
In this appendix we confirm  that a recent approach to genus 0 Gromov-Witten theory, due to Bai-Xu \cite{BX}, generalizes an established approach due to Ruan-Tian \cites{ruan96,RT95}.

% Let $(X,\omega)$ be a closed symplectic manifold, and $J$ an almost complex structure taming $\omega$.
% Gromov-Witten (GW) theory is concerned with intersection theory on $\Mbar_{0,k}(X,A;J)$, the moduli space of genus $0$ stable $J$-holomorphic maps to $X$ in class $A \in H_2(X;\Z)$. This moduli space should carry a ``fundamental class,'' whose pushforward along the evaluation-stabilization map $\Mbar_{0,k}(X,A;J) \to  X^{\times k} \times \Mbar_{0,k}$ is intersected with cycles in the codomain, yielding GW invariants.
% Defining this ``fundamental class'' for $\Mbar_{g,k}(A;J)$ is complicated by the failure of transversality, i.e., $J$-holomorphic maps $u \colon C \to X$ where the linearization of the Cauchy-Riemann operator $\overline{\partial}_{J}$ is not surjective, even for generic $J$. 

Ruan-Tian \cites{ruan96,RT95} and McDuff-Salamon \cite{McDuff_Salamon} pioneered an early approach to GW theory based on pseudocycles (cf. \autoref{def:pseudocycle}).
Pseudocycles enter GW theory when a topological restriction on $(X,\omega)$ | \emph{semipositivity} | controls the codimension of images of the boundary strata of the moduli space. For semipositive manifolds, Ruan-Tian consider  the evaluation-stabilization map (see \S\ref{sub:stable_Jnu_maps}):
\[
\M^{s}_{0,k}(X,A;J,\nu) \xrightarrow{\ev \times \st}  X^{\times k} \times \Mbar_{0,k}
\] 
$\M^{s}_{0,k}(X,A;J,\nu)$ consists of maps with smooth genus 0 domains satisfying $\overline{\partial}_J u = \nu$. For generic $(J,\nu)$, the semipositive assumption implies that $\ev \times \st$ is a pseudocycle with corresponding integral homology class $[\ev \times \st]$.
GW invariants are then encoded by the following homology classes:
\[
\sigma_{0,A,k}:= [\ev \times \st] \in H_d(X^{\times k} \times \Mbar_{0,k};\Z),
\] 
where $d= \dim_{\R}\M^{s}_{0,k}(X,A;J,\nu)$.
 Namely, GW invariants are $\Z$-valued intersection numbers of $\sigma_{0,A,k}$ with $k$ cycles from $X$ and a cycle from the smooth Deligne-Mumford space $\Mbar_{0,k}$.

The second approach to GW theory considered in this Appendix is via integral Euler cycles \cite{BX}. 
These cycles are constructed using FOP transverse perturbations $P$ in a finite-dimensional Kuranishi model for $\Mbar_{0,k}(X,A;J)$, introduced by Abouzaid-McLean-Smith \cites{AMS21,AMS24}. The isotropy-free locus $Z^*\subset P\inv(0)$ defines an integral homology class $[\Mbar_{0,k}(X,A;J)]_{\FOP}$ independent of $P$.
The invariant $[\Mbar_{0,k}(X,A;J)]_{\FOP}$ is called the \emph{integral Euler cycle of trivial isotropy type}. Roughly, $[\Mbar_{0,k}(X,A;J)]_{\FOP}$ is the degree $d$ homology class of the pseudocycle $Z^*$, defined thanks to the complex-algebraic frontier of the FOP perturbation $P$.

\begin{expectation}[{\cite{BX}*{Remark 1.8}}]\label{expectation:agreement}
    When $(X,\omega)$ is semipositive and $k \ge 3$, the integral Euler cycle $[\Mbar_{0,k}(X,A;J)]^{\FOP}$  should coincide with $\Z$-valued Ruan-Tian pseudocycle invariant.
\end{expectation}

Let $(X,\omega)$ be semipositive. Then the Ruan-Tian invariant $\sigma_{0,A,k}$ and integral Euler cycle $[\Mbar_{0,k}(X,A;J)]_{\FOP}$ are both defined. Our main result in this Appendix is:

\begin{theorem}\label{thm:FOP_GW_equality}
    $\sigma_{0,A,k}$ and $[\Mbar_{0,k}(X,A;J)]_{\FOP}$ are equal in $H_d(X^{\times k} \times \Mbar_{0,k};\Z)$.
\end{theorem}

\begin{remark}
    \autoref{thm:FOP_GW_equality} confirms Expectation \ref{expectation:agreement}. Equivalently, by \cite{Zinger}, $[\Mbar_{0,k}(X,A;J)]_{\FOP}$ determines a pseudocycle in $X^{\times k} \times \Mbar_{0,k}$ bordant the Ruan-Tian pseudocycle $\ev \times \st$.
\end{remark}

The main ingredient of the proof of \autoref{thm:FOP_GW_equality} is  \autoref{prop:general_phenomenon}, which roughly states: Whenever a moduli space of pseudoholomorphic curves $\mathfrak{M}$ defines a pseudocycle $f$ with domain $M \subset \mathfrak{M}$, the integral Euler cycle $[\frM]_{\FOP}$ is homologous to $[f]$. The proof uses two features of FOP transversality, proved in \cite{BX}: i) it generalizes classical transversality, and ii) FOP transverse sections have flexible extension properties. By assumption, the operator $\overline{\partial}_J$ is transverse over $M$ in the ordinary sense and therefore, by i), in the FOP sense. Feature ii) gives an FOP transverse extension whose image under $f$ matches $f(M)$, except in an arbitrarily small neighborhood of $f$'s limit set; but this suffices to equate the integral Euler cycle with $[f]$, according to Zinger's definition of the latter.

Namely, we apply Proposition \ref{prop:general_phenomenon} to the Ruan-Tian pseudocycle $\ev\times \st$.

\subsection{Pseudocycles and integral homology}\label{sub:pseudocycles_and_integral_homology_classes}
Let $N$ be a smooth manifold. 

Pseudocycles (\autoref{def:pseudocycle}) modulo bordism form a graded abelian group $\mathcal{H}_*(N)$ graded by pseudocycle dimension.
Zinger resolved the ``Steenrod problem'' for pseudocycles in $N$ (see also \cite{Schwarz}):

\begin{theorem}[{\cite{Zinger}*{Theorem 1.1}}]\label{thm:Zinger_iso}
    If $N$ is a smooth manifold, there is a natural isomorphism of graded abelian groups:
    \[
    \Phi \colon \mathcal{H}_*(N) \xrightarrow{\cong} H_*(N;\Z).
    \] 
\end{theorem}

\begin{construction}[{\cite{Zinger}*{\S2.2}}]\label{constr:pseudocycle_class}
    $\Phi$ is defined as follows. 
    % (For $\Phi\inv$, see Construction \ref{constr:pseudocycle_representative} and Remark \ref{rmk:Zinger_inverse}.)
    Given a $d$-dimensional pseudocycle $f\colon M \to N$, there exists a neighborhood $U$ of $\Omega_f$ such that 
    \begin{equation}
    \label{eq:acyclic-nbhd}
    H_*(U;\Z)=0 \quad \text{for} \quad *>d-2.
    \end{equation}
    The long exact sequence of the pair $(N,U)$ in degree $d$ then provides a natural isomorphism $j$:
    \[
    \cdots \to 0 \to H_d(N;\Z) \xrightarrow{j} H_d(N,U;\Z) \to 0 \to \cdots.
    \] 
    Let $M_{\cpt} \subset M$ be a compact, codimension zero submanifold-with-boundary, satisfying $f(\partial M_{\cpt}) \subset U$ and $M \setminus f\inv(U) \subset M_{\cpt}$. Then $f$ sends the relative fundamental class $[M_{\cpt}] \in H_d(M_{\cpt},\partial M_{\cpt};\Z)$ to $H_d(N,U;\Z) \cong H_d(N;\Z)$. 
\end{construction}

\begin{definition}\label{def:pseudocycle_homology_class}
    The \emph{homology class of the pseudocycle} $f$ is defined as $[f] := j\inv f_*[M_{\cpt}]$. By \cite{Zinger}*{Lemma 3.5}, $[f]$ is independent of $U$ and $M_{\cpt}$.
\end{definition}

\subsection{Moduli space of stable \texorpdfstring{$(J,\nu)$}{(J,nu)}-maps}
\label{sub:stable_Jnu_maps}
This section briefly outlines the Ruan-Tian construction of GW invariants \cites{RT97,RT95}; see also \cite{Hirschi23}*{\S6}, and \cite{McDuff_Salamon} for general background.

Let $C$ be a complex curve. A point $x \in C$ is a \emph{node} if a neighborhood of $x$ in $C$ is analytically isomorphic to a neighborhood $(0,0)$ in the curve $\{xy=0\} \subset \C^2$. We call $C$ \emph{nodal} if all its singular points are nodes. The normalization $\pi \colon \tilde C \to C$ is obtained from $C$ by  separating the branches $x=0$ and $y=0$ at each node. $\tilde C$ is smooth, and hence is equivalent to a Riemann surface with complex structure $j$. A map $u \colon C \to X$ is called a \emph{smooth nodal map} if $u$ is continuous and $u \circ \pi$ is smooth.

\begin{definition}\label{def:type_gk_Riemann_surfaces}
\hfill 
\begin{enumerate}[(a)]
    \item A \emph{nodal Riemann surface of type} $(0,k)$ is compact nodal curve $C$ of arithmetic genus $0$ with $k$ marked points $x_* = (x_1,\dots,x_k)$ disjoint from the set of nodes $\mathfrak{n}_C$. The union $\{x_1,\dots,x_k\} \cup \mathfrak{n}_C$ is called the set of \emph{special points} of $(C,x_*)$.

    \item We call $(C,x_*)$ \emph{stable} if its automorphism group is finite; equivalently, each component $\tilde C_i \subset \tilde C$ of the normalization satisfies $n_i\ge 3$,  
    where $n_i$ is the number of points in $\tilde C_i \cap \pi\inv (\mathfrak{n}_C)$. 

    \item On the other hand, a smooth nodal map $u \colon (C,x_*) \to X$ is called a \emph{stable map} if  its automorphism group 
    \[
    \Aut(u):= \{ \phi \in \Aut(C,x_*) \mid u \circ \phi = u \}
    \] 
    is finite. [The domain $(C,x_*)$ need not be stable.]

    \item When $k\ge 3$, we define the \emph{stabilization} of a nodal Riemann surface $(C,x_*)$ of type $(0,k)$ by contracting all unstable components. The stabilization $\st(C,x_*)$ is a well-defined element of the Deligne-Mumford space $\Mbar_{0,k}$.
\end{enumerate}
\end{definition}

\begin{definition}
    Let $J$ be an almost complex structure taming $\omega$. An \emph{inhomogeneous perturbation} is a complex-antilinear bundle map $\nu \colon \pi_{\bP^N}^* T\bP^N \to \pi_X^* TX$ over $\bP^N \times X$.
\end{definition}

For $k \ge 3$, the Deligne-Mumford space $\Mbar_{0,k}$ is a smooth projective variety with universal curve $\Ubar_{0,k} \to \Mbar_{0,k}$ \cite[Appendix D]{McDuff_Salamon}.
Fix a projective embedding $\phi \colon \ov{\mathcal{U}}{}_{0,k} \mono \bP^N$.

\begin{definition}\label{def:J-nu_maps}
    The \emph{moduli space $\Mbar_{0,k}(X,A;J,\nu)$ of stable $(J,\nu)$-maps in the class} $A$ is defined as the space of equivalence classes of tuples $(u,\iota,C,x_*)$, where
    \begin{enumerate}
        \item $(C,x_*)$ is a nodal Riemann surface of type $(0,k)$,
        \item $\iota \colon C \to \ov{\mathcal{U}}{}_{0,k}$ is the canonical contraction onto the fiber over $\st(C,x_*)$; and
        \item $u \colon C \to X$ is a stable map such that $u_*[C] = A$ and
        \begin{equation}
        \label{eq:J-nu}
        \overline{\partial}_J   u = (\phi\iota,  u)^* \nu,
        \end{equation}
        where $\overline{\partial}_J  u := \frac{1}{2} (d u + J\, d u \,j)$ is the complex-antilinear part of $du\colon T C \to u^*TX$.
    \end{enumerate}
    Here, $(u,\iota,C,x_*)$ and $(u',\iota',C',x_*')$ are \emph{equivalent} if there exists an isomorphism $ (C,x_*)\to (C',x_*')$ pulling back $u'$ to $u$.
\end{definition}

\begin{definition}
    We call a $(J,\nu)$-map $u \colon (C,x_*) \to X$ \emph{simple} if the associated graph $(\iota, u) \colon C \to \Ubar_{0,k} \times X$ satisfies the following conditions:
    \begin{enumerate}
        \item for each irreducible component $\Sigma \subset C$ where $(\iota, u)|_\Sigma$ is non-constant, $u|_{\Sigma}$ does not factor through a holomorphic branched covering of degree greater than one;
        \item whenever $u$ is non-constant on both irreducible components $\Sigma \ne \Sigma'$, we have $(\iota,u)(\Sigma) \ne (\iota,u)(\Sigma')$.
    \end{enumerate}
    The space of $(J,\nu)$-maps with smooth domains is denoted $\M_{0,k}^{s}(X,A;J,\nu) \subset \Mbar_{0,k} (X,A;J,\nu)$. In particular, all members of $\M_{0,k}^{s}(X,A;J,\nu)$ are simple maps in the above sense.
\end{definition}

The \emph{evaluation map} $\ev \colon \Mbar_{0,k} (X,A;J,\nu) \to X^{\times k}$ is given by evaluating a $(J,\nu)$-map $u \colon (C,x_*) \to X$ on its marked points $x_* = (x_1,\dots,x_k)$, and the \emph{stabilization map} $\st \colon \Mbar_{0,k}(X,A;J,\nu) \to \Mbar_{0,k}$ applies $\st$ to the domain curve $(C,x_*)$ provided $k\ge 3$.

\begin{definition}\label{def:semipositive}
    A closed symplectic manifold $(X,\omega)$ of dimension $2n$ is \emph{semipositive} the set of homology classes
    \[
    \{A \in \im \pi_2(X) \mid \omega(A)>0 \text{ and }3-n \le c_1(A) < 0 \}\subset H_2(X;\Z)
    \] 
    is empty.
\end{definition}

\begin{theorem}[{Ruan-Tian \cite{RT95}}]\label{thm:Ruan-Tian-result}
    There is a Baire subset $\mathcal{P^*}$ of smooth pairs $(J,\nu)$ such that:
    \begin{enumerate}[(a)]
        \item $\M^{s}_{0,k}(X,A;J,\nu)$ is a smooth, oriented manifold of dimension
        \[
        d:= 2(n-3)+ 2 c_1(A) + 2k.
        \] 
        \item When $(X,\omega)$ is semipositive, the image
        \[(\ev \times \st)(\Mbar_{0,k}(X,A;J,\nu) \setminus \M^s_{0,k}(X,A;J,\nu)\]
        has dimension at most $d-2$. Hence the evaluation-stabilization map 
        \[
        \ev  \times \st \colon \M^{s}_{0,k} (X,A;J,\nu) \lto X^{\times k} \times \Mbar_{0,k}
        \] 
        defines a pseudocycle of dimension $d$, and a homology class
        \[
        [\ev \times \st] \in H_d(X^{\times k} \times \Mbar_{0,k};\Z).
        \] 
    \end{enumerate}
    Furthermore, the bordism class of $\ev \times \st$, and thus the homology class $[\ev\times \st]$, are independent of $(J,\nu) \in \mathcal{P}^*$, the projective embedding $\phi \colon \ov{\mathcal{U}}{}_{0,k} \mono \bP^N$, and deformations of $\omega$ through semipositive forms.
\end{theorem}

\begin{definition}\label{def:GW_homology_class}
   The \emph{Gromov-Witten homology classes} of $(X,\omega)$ are defined as 
   \[
   \sigma_{0,A,k} :=  [\ev \times \st] \in H_d(X^{\times k} \times \MM_{0,k};\Z). 
   \] 
   By \autoref{thm:Ruan-Tian-result}, $\sigma_{g,A,k}$ is a symplectic deformation invariant of $\omega$ through semipositive forms.
\end{definition}

\begin{definition}\label{def:GW_homomorphism}
   For classes $\alpha \in H^*(X^{\times k};\Z)$ and $\beta \in H^*(\Mbar_{0,k};\Z)$ satisfying $\deg (\alpha) + \deg (\beta) = d$, we define the \emph{Gromov-Witten correlators of $(X,\omega)$} as the bilinear pairings
   \begin{align*}
       \GW^{X,\omega}_{0,A,k}\colon H^*(X^{\times k};\Z) \otimes H^*(\Mbar_{0,k};\Z) &\lto \Z \\
        \alpha \otimes \beta  &\lmapsto  \langle \alpha \times \beta , \sigma_{0,k,A} \rangle,
   \end{align*}
   where $\times$ is the cohomology cross product. 
\end{definition}

%%%%%%%%%%%%%%%%%%%%%%%%%%%%%%%%%%%%%%%%%%%%%%%%%%%%%%%%%%%%%%
\subsection{Bai-Xu invariants}\label{subsec:Bai-Xu_invariants}
%%%%%%%%%%%%%%%%%%%%%%%%%%%%%%%%%%%%%%%%%%%%%%%%%%%%%%%%%%%%%%

\begin{convention}[orbifolds]\label{convention:orbifolds}
We follow the conventions of \cite{BX}*{\S2} regarding orbifolds. All orbifolds $\U$ we consider a smooth and effective. We denote by $\U^*$ for the open submanifold consisting of points with trivial isotropy. 
\end{convention}

\begin{definition}
    A \emph{derived orbifold chart} $\D = (\U,\E,s_0)$ consists of an orbifold vector bundle $\E \to \U$ and a section $s_0\colon \U \to \E$. The integer $\dim \U - \rk \E$ is the \emph{virtual dimension} of $\D$. We call $\D$  \emph{compact} if $s_0\inv(0)$ is compact. An \emph{orientation} on $\D$ means an orientation on the real line bundle $\det(T\U) \otimes \det(\E^*)$.
\end{definition}

A global Kuranishi chart $(G,V,E,s)$ gives rise to a derived orbifold chart $\D := (E/G,V/G,s_0)$ of the same virtual dimension, where $s_0$ is the section $\U \to \E$ induced by $s$. This follows from the assumption that $G$ acts with finite stabilizers.

\subsubsection{Tangential structures}\label{ssub:tangential_structures} 
We now define the stable complex structure highlighted in Proposition \ref{prop:global_chart_existence}. A slightly weaker notion, called a normal complex structure, is fundamental to defining integral Euler cycles in \cite{BX}, following Fukaya-Ono's proposal \cite{FO}. Our exposition follows \cite{BX}*{\S2 and \S\S5-6}.

Global Kuranishi charts for $\Mbar_{g,k}(X,A,J)$ were first constructed by Abouzaid-McLean-Smith \cite{AMS21} (genus zero), and  independently extended to all genus by Abouzaid-McLean-Smith \cite{AMS24} and Hirschi-Swaminathan \cite{HirschiSwaminathan2024}. Hirschi \cite{Hirschi23} later constructed a global Kuranishi chart for the moduli space of $(J,\nu)$-maps:

\begin{proposition}[{\cite{Hirschi23}*{\S6.2}}]\label{prop:Hirschi_chart_existence}
    There exists a smooth, global Kuranishi chart $(G,V,E,s)$ for $\Mbar_{0,k}(X,A;J,\nu)$, whose virtual dimension is the expected dimension of $\Mbar_{0,k}(X,A;J,\nu)$. Furthermore, there exists a continuous $G$-invariant map $  V \lto X^{k} \times \Mbarmu_{0,k}$ extending the evaluation-stabilization map $\ev \times \st$. 
\end{proposition}

\begin{remark}
    In order to define the FOP invariants, the chart constructed in \autoref{prop:Hirschi_chart_existence} needs a stable complex structure (see \autoref{def:Kuranishi_acs} below). Strictly speaking, Hirschi's paper \cite{Hirschi23} does not perform this construction for the chart $(G,V,E,s)$. However, adapting the construction from \cite{HirschiSwaminathan2024}*{\S5.5} to include inhomogeneous perturbations would supply the stable complex structure on $(G,V,E,s)$.
\end{remark}

\begin{definition}\label{def:Kuranishi_acs}
$\,$
    \begin{enumerate}[(a)]
        \item A \emph{stable complex structure} on a global Kuranishi chart $(G,V,E,s)$ is an equivalence class of quadruples $(k,F_0,F_1,\phi)$, where $k$ is a nonnegative integer, $F_0,F_1 \to V$ are $G$-equivariant complex vector bundles, and 
    \[
    \phi \colon \Rtriv^k \oplus E \oplus F_0 \xrightarrow{\cong}  F_1
    \] 
    is an isomorphism of $G$-equivariant real vector bundles. The equivalence relation $\sim$ is generated as follows. Define $\phi_0 \colon \Rtriv^2\to  \Ctriv$ fiberwise by $\phi(x,y):= x + iy$. We then declare $(k,F_0,F_1,\phi) \sim (k+2,F_0,F_1\oplus \Ctriv,\phi \oplus \phi_0)$ and $(k,F_0,F_1,\phi) \sim (k,F_0\oplus F, F_1\oplus F, \phi\oplus \id_F)$ for all complex vector bundles $F \to V$.

    \item A {stable complex structure} on an orbifold vector bundle $\E \to \U$ is an equivalence class of quadruples $(k,\F_0,\F_1,\phi)$ where $\F_0,\F_1,\to \U$ are complex vector bundles and $\phi \colon \Rtriv^k \oplus \E \oplus \F_0 \xrightarrow{\cong}  \F_1$ is an isomorphism of real orbifold vector bundles; the equivalence relation inverts stabilization by $\Ctriv$ and by (ordinary) complex vector bundles $F \to \U$, as in (a).

    \item A stable complex structure on a derived orbifold $\D = (\U,\E,s_0)$ is a pair of stable complex structures for $T\U$ and $\E$.
    \end{enumerate}
\end{definition}
    % consists of $G$-invariant  complex structures for $E$ and $TV-\frg$, where $\frg$ denotes the trivial bundle with fiber ${\rm Lie}(G)$. Equivalently: $E$ is a complex $G$-bundle and there is an isomorphism of complex $G$-bundles
    % \[
    % TV \oplus \Rtriv^k \oplus W \cong \frg \oplus E
    % \] 
    % for some complex $G$-representation $W$ and $k\ge 0$. 
\begin{remark}
    When $\U = V/G$ and $\E = E/G$ are obtained from the Kuranishi chart, structure (a) implies (c): Let $(k,F_0,F_1,\phi)$ be given on $E$, and choose a stable complex structure $(k',F_0',F_1',\phi')$ on $TV/\frg$, where $\frg := \ker (d\pi)$ and $\pi \colon V \to V/G$. Now, $(TV/\frg)/G$ is canonically isomorphic to $T\U$. Passing to $G$-quotients defines stable complex structures for $T\U$ and $\E$, in the sense of (b).
\end{remark}

Given the orbifold vector bundle $T\U$ and $\E$, a normal complex (NC) structure \cite{BX}*{Definitions 2.17 and 5.1} specifies compatible complex structures on the nontrivial isotropy summands in each of these bundles.

\begin{remark}[{see \cite{BX}*{Proposition 5.4}}]
    A stable complex structure on $\D = (\U,\E,s)$ gives rise to a normal complex structure and an orientation, after performing a suitable stabilization. 
\end{remark}

\subsection{Fukaya-Ono-Parker perturbations}\label{sub:fukaya_ono_parker_perturbations}
For an oriented, normally complex orbifold vector bundle pair $\E \to \U$, a versatile notion of \emph{Fukaya-Ono-Parker} (FOP) \emph{transversality} for sections was introduced by Bai-Xu \cite{BX}*{\S\S2-4}. The definition is rather formidable; we are content to summarize the following existence and properties of these sections for later use:

\begin{theorem}[{\cite{BX}*{Theorem 1.1}}]\label{thm:black_box}
    Let $\E \to \U$ be a normally complex orbifold vector bundle pair of virtual dimension $d$. Denote by $\Gamma(\U,\E)$ the space of smooth sections. There exists a $C^0$-dense subset $\Gamma^{\FOP}(\U,\E) \subset \Gamma(\U,\E)$ of \emph{FOP transverse sections}, enjoying the following properties:
    \begin{itemize}
        \item {\sc Classical Transversality:} When $\U$ is a manifold, FOP transverse sections coincide with classically transverse sections. In particular, over the isotropy free locus $\U^* \subset \U$ (which is a smooth manifold), an FOP transverse section is transverse in the usual sense. 

        \item {\sc Locality:} The restriction of an FOP transverse section to an open subset of $\U$ is FOP transverse.

        \item {\sc Extension Property A:} Let $\Y \subseteq \U$ be a closed subset, and suppose that $s_0 \in \Gamma(\U,\E)$ is FOP transverse on a neighborhood of $\Y$. Then there exists $s \in \Gamma^{\FOP}(\U,\E)$ which agrees with $s_0$ near $\Y$ and satisfies 
        \[
        \|s_0 - s\|_{C^0} \le \delta
        \] 
        for any continuous norm on $\E$ and any $\delta>0$.

        \item {\sc Stabilization:} Suppose that $\pi \colon \F \to \U$ is a normally complex orbifold vector bundle. Then the total space $\F$ carries an NC structure, and the stabilization map
        \begin{align*}
              \Gamma(\U,\E) &\lto \Gamma(\F, \pi^*\E\oplus \pi^*\F) \\
             s&\lmapsto \pi^*s \oplus \tau_{\F}
         \end{align*} 
         takes FOP transverse sections to FOP transverse sections, where $\tau_{\F}$ is the tautological section of $\pi^*\F$.

        \item {\sc Stratified Regularity:} The zero locus $Z$ of an FOP transverse section $s$ is a Thom-Mather stratified space (see \S\ref{sub:integral_euler_cycles}). The strata of $Z$ are indexed by a countable partially ordered set $\frZ^{\univ}_d$, defined independent of $s \in \Gamma^{\FOP}(\U,\E)$. Moreover, $\frZ^{\univ}_d$ contains a distinguished maximal element $\theta_d$ which labels the isotropy-free stratum $Z^*:= Z \cap \U^*$. 

        \item {\sc Pseudocycle:} In particular, for any $s\in \Gamma^{\FOP}(\U,\E)$ with zero locus $Z$, the isotropy-free stratum $Z^*$ is a smooth $d$-dimensional manifold. Moreover, its frontier
        \[
       \frd Z:= \overline{Z^*} \setminus Z^*
        \] 
        is the union of images of smooth maps from manifolds of dimension at most $d - 2$. The closure of $Z^*$ is a stratified pseudomanifold.
    \end{itemize}
\end{theorem}

The {\sc Pseudocycle} property follows from {\sc Stratified Regularity}, see \S\ref{sub:integral_euler_cycles}. The latter property is needed to define a {fundamental class} for $\ov{Z^*}$, thereby constructing integral Euler cycles for $\E \to \U$.

We now state a slight refinement of {\sc Extension Property A}, whose proof is similar to \cite{BX}*{Lemma 5.7}: 

\begin{corollary}[{\sc Extension Property B}]\label{prop:extension_property}
    Let $\D =(\U,\E,s_0)$ be a compact, normally complex derived orbifold. Let $\V$ be a neighborhood of $s_0\inv(0)$. If $s_0$ is FOP transverse near a closed subset $\Y \subset \U$, then there exists $s \in \Gamma^{\FOP}(\U,\E)$ such that $s$ agrees with $s_0$ near $\Y$, and $s\inv(0) \subset \V$. 
    \begin{proof}
        Choose an inner product on $\E$ inducing a norm $|\cdot|$ on sections. Choose a precompact neighborhood $\V_0$ of $s_0\inv(0)$ such that $\ov{\V_0} \subset \V$. Then on the closed set $\U \setminus \V_0$, $|s_0|$ is strictly positive. We must rescale it to be bounded away from zero. Choose a continuous function $\ve \colon \U \to (0\ infty)$ satisfying $2\ve(x) < |s_0(x)|$ for all $x \not \in \V_0$. Such a function is constructed using a partition of unity.

        Now we choose a smooth section $s_1$ which agrees with $s_0$ near $\mathcal Y$ and satisfies $|s_1 - s_0|< \ve /2$. Let $\delta := 1/2$. Applying {\sc Extension Property A} using the re-scaled normal $|\cdot |/\ve$, we obtain an FOP transverse section $s$ which agrees with $s_1$ (hence also $s_0$) near $\mathcal Y$, and satisfies $|s - s_0|< \ve$. In particular, $s_1$ is non-vanishing outside $\V_0$. Hence $s_1$ defines an FOP perturbation in the sense of \autoref{def:FOP_perturbation} below.
    \end{proof}
\end{corollary}

\begin{definition}\label{def:FOP_perturbation}
    Let $\D = (\U,\E,s_0)$ be a compact, normally complex derived orbifold. A \emph{Fukaya-Ono-Parker perturbation} is an FOP transverse section $s\colon \U \to \E$ such that
    \[
    |s_0(x) - s(x)| < |s_0(x)|
    \] 
    for all $x$ away from some precompact neighborhood of $s_0\inv(0)$. In particular, the zero locus of an FOP perturbation is compact. {\sc Extension Property B} above shows that FOP perturbations exist.
\end{definition}

\subsection{Integral Euler cycles}\label{sub:integral_euler_cycles}

\subsubsection{Thom-Mather stratified spaces} 
Let $X$ be a topological space.
A \emph{stratification} on $X$ is a collection $\frX =\{X_\alpha\}$ of disjoint, locally closed subsets whose union is $X$. (We do not require the $X_\alpha$ to be connected.) Moreover, $\frX$ is locally finite and satisfies the \emph{axiom of frontier}: $X_\alpha \cap \overline{X_\beta} \ne \varnothing$ implies $X_\alpha \subset \overline{X_\beta}$. This axiom defines a partial order $<$ on $\frX$.

\begin{definition}
    A \emph{Thom-Mather stratified space} is a pair $(X,\frX)$, where:
    \begin{enumerate}
        \item $X$ is second countable, locally compact, and Hausdorff.
        \item $\frX = \{X_\alpha\}$ is a stratification by smooth manifolds $X_\alpha$.
        \item A set of \emph{control data} $\frT = \{ (N_\alpha, \pi_\alpha, \rho_\alpha) \mid X_\alpha \in \frX \}$ exists for $\frX$;
        here $N_\alpha \subseteq X$ is an open neighborhood of $X_\alpha$, $\pi_\alpha \colon N_\alpha \to X_\alpha$ is a continuous retraction, and $\rho_\alpha \colon N_\alpha \to [0,\infty)$ is a continuous function, which together satisfy:
        \begin{enumerate}
            \item $X_\alpha = \rho\inv_\alpha(0)$.
            \item For strata $X_\alpha, X_\beta \in \frX$, define $N_{\beta \alpha}:= N_\alpha \cap X_\beta$ (an open subset of $X_\beta$), $\pi_{\beta \alpha}:= \pi_\alpha |_{N_{\beta \alpha}}$, and $\rho_{\beta \alpha}:= \rho_{ \alpha}|_{N_{\beta \alpha}}$. We require that
            \[
            (\pi_{\beta \alpha},\rho_{\beta \alpha}) \colon N_{\beta \alpha} \lto X_\alpha \times (0,\infty)
            \] 
            is a smooth submersion for all pairs of strata $(X_\alpha,X_\beta)$.
            \item For any three strata $X_\alpha, X_\beta, X_\g$,
            \[
            \pi_{\beta \alpha} \circ \pi_{\g\beta } = \pi_{\g \alpha} \qand \rho_{\beta \alpha} \circ \pi_{\g\beta } = \rho_{\g \alpha}
            \] 
            whenever both sides of the equation are defined.
        \end{enumerate}
    \end{enumerate}
\end{definition}

% $X$ is a \emph{Thom-Mather stratified space} if the $X_\alpha$ are smooth manifolds equipped with ``control data'' regularizing the normal behavior of each stratum; for the precise definition, see \cite[\S C]{BX}. 

A Thom-Mather stratified space is filtered by dimension: $X = X_n \supseteq X_{n-1} \supseteq \cdots $ where $X_k$ is the union of strata of dimension $\le k$. Each $X_k$ is evidently a Thom-Mather stratified space. 

\begin{definition}
    $X$ is a \emph{Thom-Mather stratified pseudomanifold}\footnote{Beware that in \cites{RT95,RT97}, the term pseudomanifold has a slightly different meaning; see \cite{RT97}*{p. 464}.} if $X_{n-1} = X_{n-2}$; i.e., $X$ has no strata of dimension $n-1$.
\end{definition} 

\subsubsection{Fundamental classes}
The construction of a fundamental class for a compact,  Thom-Mather stratified pseudomanifold hinges on the existence of a triangulation respecting the stratification.
\begin{theorem}[{Goresky \cite{Goresky_triangulation}}]\label{thm:Goresky_triangulation}
    If $(X,\frX)$ is a Thom-Mather stratified space, there exists a polyhedral complex $K$ and a homeomorphism $h \colon |K| \to X$ such that for each stratum $X_\alpha$, the preimage $h\inv(\overline{X_\alpha})$ is a subcomplex of $K$, and $h \colon h\inv(X_\alpha) \to X_\alpha$ is a smooth triangulation.
\end{theorem}
% Dependence on control data
\begin{corollary}\label{cor:vanishing_above_top_degree}
    $H_*(X_k) = 0$ for $* > k$.
    \begin{proof}
        \autoref{thm:Goresky_triangulation} applied to the Thom-Mather stratified space $X_k$.
    \end{proof}
\end{corollary}

% \begin{proposition}[{Goresky \cite{Goresky_thesis}*{0.5.1}}]\label{prop:Goresky_nbhd}
%     Let $Q \subset X$ be a closed union of strata of a Thom-Mather stratified space $(X,\frX = \{X_\alpha\})$. Then for sufficiently small $\ve>0$, the inclusion of $Q$ into
%     \[
%     \bigcup_{X_\alpha \subset Q} N_\alpha(\ve)
%     \] 
%     is a homotopy equivalence, where $N_\alpha(\ve):= \rho_\alpha\inv[0,\ve)$ are defined using control data for $(X,\frX)$.
% \end{proposition}
% \begin{lemma}[{\cite[\S2.2]{Goresky_thesis}}]\label{lem:retract}
%     There exists a neighborhood $\mathscr{O}_{n-1} \supset X_{n-1}$, defined in terms of control data for $(X,\frX)$, such that the inclusion $X_{n-1} \to \mathscr{O}_{n-1}$ is a homotopy equivalence.
% \end{lemma}

Let $X$ be a compact Thom-Mather stratified pseudomanifold of dimension $n$. Assume that $X^* \subset X$, the union of the $n$-dimensional strata of $X$, is oriented. Choose  a neighborhood $\mathscr{O}_{n-1} \supset X_{n-1}$ in $X$ such that the inclusion $X_{n-1} \to \mathscr{O}_{n-1}$ is a homotopy equivalence. 

Note that $X^* \setminus (X^* \cap \mathscr{O}_{n-1})$ is compact.
Hence (see e.g. \cite{MilnorStasheff}*{Theorem A.8}) there is a unique orientation class in
\[
H_n(X^*,X^* \cap \mathscr{O}_{n-1})  
    \cong H_n(X,\mathscr{O}_{n-1}) 
    \cong H_n(X,X_{n-1}).
\] 
We write $\fro_X \in H_n(X,X_{n-1})$ for the image of the orientation class. The group $H_n(X,X_{n-1})$ also fits into the long exact sequence of the pair $(X,X_{n-1})$: 
\[
0 \to H_n(X) \xrightarrow{j} H_n(X,X_{n-1}) \xrightarrow{\partial}  H_{n-1}(X_{n-1}) \to \cdots.
\] 
The pseudomanifold property and Corollary \ref{cor:vanishing_above_top_degree} imply $H_{n-1}(X_{n-1})=0$, so $j$ is an isomorphism. 

\begin{definition}
    The \emph{fundamental class} $[X] \in H_n(X)$ is defined as $j\inv(\fro_X)$.
\end{definition}

\subsubsection{Integral Euler cycles}
Let $s \colon \U \to \E$ be an FOP transverse perturbation with zero set $Z$. By the {\sc Stratified Regularity} result of Theorem \ref{thm:black_box}, $Z$ is a compact Thom-Mather stratified space, and its trivial isotropy stratum $Z^*$ is a smooth oriented $d$-manifold, where $d$ is the virtual dimension of $\D= (\U,\E,s_0)$. To capture the fundamental class of the isotropy free stratum $Z^*$ only, we consider the Thom-Mather stratified space $X:= \ov{Z^*}$.

\begin{definition}\label{def:integral_euler_cycle}
    \hfill 
    \begin{enumerate}[(a)]
        \item The \emph{integral Euler cycle with trivial isotropy type}, $\eu(\D) \in H_d(\U;\Z)$, is defined as $i_*[X] \in H_d(\U;\Z)$ where $i \colon X \mono \U$ is the inclusion. 
        \item Let $\D=(\U,\E,s_0)$ denote the normally complex derived orbifold chart for $\Mbar_{0,k}(X,A;J,\nu)$ from \autoref{prop:Hirschi_chart_existence}. We then define
        \begin{equation}
            [\Mbar_{0,k}(A;J,\nu)]_{\FOP}:= (\ev\times \st)_*\eu(\D),
        \end{equation}
    \end{enumerate}
\end{definition}

\begin{theorem}[{\cite{BX}*{Theorem 1.5, Theorem 1.7}}]\label{thm:FOP_welldefined_invt}
    Given an oriented, normally complex derived orbifold chart $\D = (\U,\E,s_0)$ for $\Mbar_{0,k}(X,A;J,\nu)$, the integral Euler cycle $\eu(\D)$ is independent of the choice of FOP transverse perturbation used to define it. Furthermore, the integral homology classes 
    \[
    [\Mbar_{0,k}(X,A;J,\nu)]_{\FOP}, \in H_d(X^{\times k} \times \Mbar_{0,k};\Z)
    \]  
    are symplectic deformation invariants of $(X,\omega)$.
\end{theorem}

\begin{remark}\label{rmk:other_euler_cycles}
    The paper \cite{BX} defines a family of integral Euler cycles $\eu_\theta(\D) \in H_*(\U;\Z)$ indexed by $\theta \in \frZ^{\univ}_d$ (cf. \autoref{thm:black_box} | {\sc Stratified Regularity}, and \cite{BX}*{\S3.2} for more details). $\eu_\theta(\D)$ is defined as the fundamental class of $\overline{Z_\theta}$, where $Z_\theta \subset Z$ is the stratum of some FOP transverse perturbation $Z$; its homological degree is $ \dim Z_\theta$.
    A maximal element $\theta_d \in \frZ^{\univ}_d$ corresponds to the stratum of $Z^* = Z_{\theta_d}$ with trivial isotropy type. So the integral Euler cycle denoted $\eu(\D)$ in \S\ref{sub:integral_euler_cycles} is precisely $\eu_{\theta_d}(\D)$. 
\end{remark}

We note one further invariance property of the FOP invariants required for the proof of \autoref{thm:pi1_divisibility}.

\begin{proposition}\label{prop:FOP_germ_equivalence}
    Let $\D = (\U,\E,s_0)$ be an oriented, normally complex derived orbifold chart. If $\iota \colon \U' \mono \U$ is an open embedding onto a neighborhood of $s_0\inv(0)$, and $\D' := (\U', \E|_{\U'}, s_0|_{\U'})$ is given the induced orientation and normal complex structure, then 
    \[
    \iota_*\eu(\D') = \eu(\D) \quad\text{in} \quad H_d(\U;\Z).
    \]
    \begin{proof}
        See \cite[Lemma 5.9]{BX}.
    \end{proof}
\end{proposition}

%%%%%%%%%%%%%%%%%%%%%%%%%%%%%%%%%%%%%%%%%%%%%%%%%%%%%%%%%%%%%%
\subsection{Comparison of FOP and GW invariants}\label{subsec:comparison_of_invariants}
%%%%%%%%%%%%%%%%%%%%%%%%%%%%%%%%%%%%%%%%%%%%%%%%%%%%%%%%%%%%%%
We are now in a position to prove \autoref{thm:FOP_GW_equality}. The argument runs as follows. Fix a generic pair $(J,\nu)$, and consider the moduli space $\Mbar_{0,k}(A;J,\nu)$. We prove that its integral Euler cycle from \autoref{def:integral_euler_cycle} (b) is homologous to $[\ev \times \st]$, the class of the Ruan-Tian pseudocycle. 

\begin{convention}
    Throughout this subsection, all homology groups have integer coefficients.
\end{convention}

\begin{proposition}\label{prop:general_phenomenon}
    Let $\D = (\U,\E,s_0)$ be a compact, normally complex derived orbifold chart of virtual dimension $d$. Suppose that $s_0$ is smooth and transverse over $M\subseteq  s_0\inv(0) \cap \U^*$, which is a relatively open subset of $K:= s_0\inv(0)$. Let $f \colon \U \to N$ be a continuous map to a smooth manifold $N$ such that $f|_M$ is a $d$-dimensional pseudocycle, and that $f(K \setminus M)$ has dimension at most $d-2$ in $N$.
    Then $f_*\eu(\D) = [f|_M]$ in $H_{d}(N)$. 

    \begin{remark}
        When $f$ is the Ruan-Tian pseudocycle $\ev \times \st$, $M$ is the space $\M^s_{0,k}(X,A;J,\nu)$, and $K$ is $\Mbar_{0,k}(X,A;J,\nu)$. Then \autoref{thm:Ruan-Tian-result}(b) ensures that the image of $K \setminus M$ has dimension at most $d-2$ in the target $N = X^{\times k} \times \Mbar_{0,k}$.
    \end{remark}
    
    \begin{proof}
        We fix the orientation on $M$ determined by the (transverse) section $s_0|_M$.
        Following the construction of $[f]$ in \S\ref{sub:pseudocycles_and_integral_homology_classes}, we fix a relative homology representative of $[f]$ as follows: Choose a neighborhood $U$ of $\Omega_f$ in $N$ satisfying $H_*(U) = 0$ for all $*>d-2$. Put $\W := f\inv(U)$. Pick a compact, codimension zero submanifold-with-boundary $M_{\cpt} \subset M$, satisfying $\partial M_{\cpt} \subset \W$ and $M \setminus (M \cap \W) \subset {\rm int} \, M_{\cpt}$. Giving $M_{\cpt}$ the orientation induced from $M$, the isomorphism $j \colon H_d(N) \to H_d(N,U)$ from the long exact sequence of the pair $(N,U)$ defines $[f]$ uniquely via $f_*[M_{\cpt}] = j [f]$; here $[M_{\cpt}]$ denotes the fundamental class in $H_d(M_{\cpt},\partial M_{\cpt})$.

        Let $\W'$ be a precompact open neighborhood of $M_{\rm cpt}$ with closure contained in $\U^*$.
        tubular neighborhood of $M_{\cpt} \setminus \partial M_{\cpt}$ in the smooth manifold $\U^*$. Then $\V:= \W' \cup \W$ covers $K$. Near the compact subset $\ov{\W'} \subset \U^*$, the section $s_0$ is transverse in the ordinary sense, by construction of $\W'$. By the {\sc Classical Transversality} property in Theorem \ref{thm:black_box}, $s_0$ is FOP transverse near the closed subset $\ov{\W'}\subset \U$. So by {\sc Extension Property B}, there exists an FOP transverse perturbation $s$ such that $s$ agrees with $s_0$ near $\ov{\W'}$ and $s\inv(0) \subset \W' \cup \W$. Therefore
        \begin{equation}\label{eq:M_cpt_in_Z}
            M_{\cpt} \subset Z^* := s\inv(0) \cap \U^*,
        \end{equation}
        with the given orientation. Furthermore, every zero of $s$ outside $\W$ is contained in $\W'$, and hence in $K \setminus \W \subset {\rm int}\, M_{\cpt}$.
        In particular, setting $X:= \ov{Z^*}$, we have
        \begin{equation}\label{eq:boundaries_in_W}
            X \setminus{\rm int}\, M_{\cpt} \subset \W \qand \frd X := X \setminus Z^* \subset \W.
        \end{equation}
        The fundamental class of $X$ defines $\eu(\D)$, the integral Euler cycle with trivial isotropy type. 
        Recall that $[X]$ is defined in terms of the orientation class $\fro_X\in H_d(X,\frd X)$. To equate $[f|_M]$ and $f_*[X]$, we work with the relative classes $f_*[M_{\cpt}]$ and $f_*\fro_X$.
        We claim that these classes agree in $H_d(N,U)$ after applying the map $f$:

        \begin{lemma}\label{lem:rel_equality}
            $f_*[M_{\cpt}] = f_*\fro_X$ in $H_d(N,U)$.
            \begin{proof}
                The class $\fro_X$ is given in terms of the triangulation on $X$ from Theorem \ref{thm:Goresky_triangulation}, which restricts to a smooth triangulation of the top-dimensional stratum $Z^* \subset X$. The manifold-with-boundary $M_{\cpt}$ is contained in $Z^*$ by \eqref{eq:M_cpt_in_Z}. It is a standard fact (see \cite{Munkres}*{Problem 10.14}) that we can ``adapt'' the triangulation on $Z^*$ to triangulate the submanifold $M_{\cpt} \subset Z^*$; i.e. we may assume that $M_{\cpt}$ and $\partial M_{\cpt}$ are smoothly triangulated subcomplexes of $Z^*\subset X$.

                The orientation class $\fro_X \in H_d(X,\frd X)$ is represented by a finite sum of $d$-simplices with homology boundary $\partial \fro_X$ contained in $\frd X \subset \W$ by \eqref{eq:boundaries_in_W}. Similarly, $[M_{\cpt}]$ is represented by a sum of $d$-simplices with boundary in the subcomplex $\partial M_{\cpt}$. Furthermore, $M_{\cpt}$ was constructed so that $\partial M_{\cpt} \subset \W$, again by \eqref{eq:boundaries_in_W}. Thus the boundary of $[M_{\cpt}] - \fro_X$ is contained in $\W$. Applying the map of pairs $f\colon (\U,\W) \to (N,U)$, we conclude that $f_*[M_{\cpt}] = f_*\fro_X$, as  asserted. 
            \end{proof}
        \end{lemma}

        Now we finish proving \autoref{prop:general_phenomenon}. The classes $[X]$ and $[f]$ were defined using the long exact sequences of the pairs $(X, \frd X)$ and $(N,U)$, respectively. In degree $d$, these sequences yield the horizontal arrows in the following diagram (cf. Definitions \ref{def:pseudocycle_homology_class} and \ref{def:integral_euler_cycle} (a)):
        \begin{equation}
        \label{eq:rel-square}
        \begin{tikzcd}
            {H_d(X)} && {H_d(X,\frd X)} \\
            {H_d(N)} && {H_d(N,U),}
            \arrow["\cong", from=1-1, to=1-3]
            \arrow["{f_*}"', from=1-1, to=2-1]
            \arrow["{f_*}", from=1-3, to=2-3]
            \arrow["\cong", from=2-1, to=2-3]
        \end{tikzcd}
        \end{equation}
        which commutes by naturality of the long exact sequence of the pair. By definition, $[X] \mapsto \fro_X$ and $[f] \mapsto f_*[M_{\cpt}]$ under the horizontal isomorphisms. By Lemma \ref{lem:rel_equality} and commutativity of \eqref{eq:rel-square}, we conclude that $f_*[X] = [f]$ in $H_d(N)$. This proves Proposition \ref{prop:general_phenomenon}.
    \end{proof}
\end{proposition}

\autoref{prop:general_phenomenon} immediately implies the equality of the integral Euler cycle and Ruan-Tian pseudocycle:
\begin{corollary}\label{cor:perturbed_FOP_GW_equality}
    Let $\eu(\D) \in H_d(\U;\Z)$ denote the integral Euler cycle obtained from the normally complex derived orbifold chart $\D=(\U,\E,s_0)$ for $\Mbar_{0,k}(X,A;J,\nu)$, and define $[\Mbar_{0,k}(X,A;J,\nu)]_{\FOP} := (\ev\times \st)_*\eu(\D)$. Then 
    \[
    [\Mbar_{0,k}(X,A;J,\nu)]^{\FOP} = [\ev \times \st]
    \] 
    in $H_d(X^{k} \times \Mbar_{0,k};\Z)$. 
\end{corollary}

Finally, we argue that the inhomogeneous perturbation term $\nu$ defining the moduli space $\Mbar_{0,k}(X,A;J,\nu)$ in \autoref{thm:Ruan-Tian-result}, can be ``turned off'' without changing the FOP invariants in $X^{\times k} \times \Mbar_{0,k}$.

Suppose that $\D_i = (\U_i, \E_i, s_i)$ are compact ONC derived orbifolds without boundary. $\D_1$ and $\D_2$ are called \emph{cobordant} if there exists a compact ONC derived orbifold $\tilde \D = (\tilde \U, \tilde \E, \tilde s)$ with boundary, such that $\partial \tilde \D  := (\partial \tilde \U, \tilde \E|_{\partial \tilde \U}, \tilde s |_{\partial \tilde \U})$ is isomorphic to $(-\D_0) \sqcup \D_1$ as ONC derived orbifolds. 

\begin{proposition}[{Hirschi \cite[\S6]{Hirschi23}}]\label{prop:Hirschi_cobordism}
    For any inhomogeneous perturbation $\nu$, the moduli spaces $\Mbar_{0,k}(X,A;J)$ and $\Mbar_{0,k}(X,A;J,\nu)$ carry cobordant ONC derived orbifold charts. 
    \begin{proof}
        In \cite[\S6]{Hirschi23}, Hirschi constructs a compact ONC derived orbifold $\tilde \D = (\tilde \U, \tilde \E, \tilde s)$ with boundary, for the moduli space of maps satisfying $\overline{\partial}_J u = t \nu$, parametrized by $t \in [0,1]$. The boundary $\partial \D = (-\D_0) \sqcup \D_1$, where $\D_0$ is the ONC derived orbifold chart for $\Mbar_{0,k}(X,A;J) \equiv \Mbar_{0,k}(X,A;J,0)$ constructed in \cite{HirschiSwaminathan2024}, and $\D_0$ is the derived orbifold chart for $\Mbar_{0,k}(X,A;J,\nu)$ considered in \autoref{prop:Hirschi_chart_existence}.
    \end{proof}
\end{proposition}

Now, we can invoke the cobordism invariance property of integral Euler cycles to conclude the proof of \autoref{thm:FOP_GW_equality}. Let $\tilde \D$ be the compact ONC cobordism obtained from \autoref{prop:Hirschi_cobordism}, and let $\iota\colon \U_1 \sqcup \U_2 \to \partial \tilde \U$ denote the diffeomorphism obtained from it. According to \cite[Lemma 5.11]{BX}, for each isotropy type $\theta \in \frZ^{\univ}_d$, there is a homology class $a_\theta \in H_{d+1}(\tilde \U, \partial \tilde \U;\Z)$ such that 
\[
\iota_*(\chi^{\FOP}_\theta(\D_1) - \chi^{\FOP}_\theta(\D_0)) = \partial a_\theta. 
\]
Therefore, the pushforwards of these two integral Euler cycles by the evaluation-stabilization map coincide in $X^{\times k} \times \Mbar_{0,k}$:
\[
 [\Mbar_{0,k}(X,A;J)]^{\FOP} = [\Mbar_{0,k}(X,A;J,\nu)]^{\FOP}.
\]
Now, by \autoref{cor:perturbed_FOP_GW_equality} we obtain
\[
[\Mbar_{0,k}(X,A;J)]^{\FOP} = [\ev \times \st] =: \sigma_{0,A,k},
\]
the homology class of the Ruan-Tian pseudocycle. This completes the proof of \autoref{thm:FOP_GW_equality}. \qed

\bibliographystyle{alpha}
\bibliography{references}

\end{document}